\documentclass[reqno, a4paper, 12pt]{amsart}

\usepackage[utf8]{inputenc}
\usepackage[T1]{fontenc}
\usepackage[english]{babel}

\usepackage{fullpage}

\usepackage{graphicx}
\usepackage{amsmath}
\usepackage{amssymb}
\usepackage{comment}
\usepackage{mathtools}
\usepackage{microtype}
\usepackage{multicol}
\usepackage{algorithm}
\usepackage{algorithmic}

\usepackage{xcolor}
\usepackage{amsthm}

\definecolor{blue}{RGB}{34,199,221}
\usepackage[colorlinks=true, linkcolor=blue, urlcolor=blue, citecolor=blue]{hyperref}
\usepackage[capitalise]{cleveref}

\usepackage{mdframed}
\usepackage{xpatch} 
\makeatletter
\xpatchcmd{\endmdframed}
  {\aftergroup\endmdf@trivlist\color@endgroup}
  {\endmdf@trivlist\color@endgroup\@doendpe}
  {}{}
\makeatother

\mdfdefinestyle{eBox}{
skipabove=7pt,skipbelow=7pt,
rightline=false,leftline=true,topline=false,bottomline=false,
linecolor=blue,
backgroundcolor=blue!10,
innerleftmargin=5pt,innerrightmargin=5pt,innertopmargin=0pt,
leftmargin=0cm,rightmargin=0cm,
linewidth=4pt,
}

\mdfdefinestyle{pBox}{
skipabove=7pt,skipbelow=7pt,
rightline=false,leftline=true,topline=false,bottomline=false,
linecolor=blue,
innerleftmargin=5pt,innerrightmargin=5pt,innertopmargin=0pt,
leftmargin=0cm,rightmargin=0cm,
linewidth=4pt,
}

\newtheorem{theorem}{Theorem}
\newtheorem{proposition}[theorem]{Proposition}
\AddToHook{env/proposition/begin}{\crefalias{theorem}{proposition}}

\AddToHook{env/corollary/begin}{\crefalias{proposition}{corollary}}
\newtheorem{lemma}[theorem]{Lemma}
\AddToHook{env/lemma/begin}{\crefalias{theorem}{lemma}}

\AddToHook{env/rem/begin}{\crefalias{theorem}{remark}}

\surroundwithmdframed[style=eBox]{theorem}
\surroundwithmdframed[style=pBox]{proposition}
\surroundwithmdframed[style=pBox]{lemma}
\surroundwithmdframed[style=pBox]{corollary}

\crefname{equation}{Equation}{Equations}
\Crefname{equation}{Equation}{Equations}

\renewcommand{\(}{\left(}
\renewcommand{\)}{\right)}
\newcommand{\E}[1]{\mathbb{E}\left[ #1 \right]}
\newcommand{\V}[1]{\mathbb{V}\left[ #1 \right]}

\newcommand{\e}{\mathbf{e}}
\newcommand{\CRT}{\(\mathcal{T}_\e,r_\e,d_{\mathcal{T}_\e},\nu_\e\)}
\renewcommand{\c}{\mathfrak{c}}
\newcommand{\g}{\mathfrak{g}}

\newcommand{\C}{\mathbf{C}}
\renewcommand{\t}{\mathfrak{t}}
\newcommand{\T}{\mathbf{T}}
\renewcommand{\b}{\mathfrak{b}}
\newcommand{\cC}{\mathcal{C}}
\newcommand{\TT}{T^*}
\newcommand{\TTa}{T^\dagger}
\newcommand{\Set}{\mathrm{Set}}
\newcommand{\N}{\mathbb{N}_0}
\newcommand{\Z}{\mathbb{Z}}
\newcommand{\R}{\mathbb{R}}
\renewcommand{\sp}{\operatorname{sp}}

\newcommand{\Corr}{\mathrm{Corr}}
\newcommand{\dis}{\mathrm{dis}}
\newcommand{\GH}{\mathrm{GH}}
\newcommand{\GHP}{\mathrm{GHP}}

\newcommand{\SPclass}{\mathcal{G}}

\newcommand{\serpar}{SP~}
\newcommand{\partialx}{\frac{\partial}{\partial x}}
\newcommand{\partialy}{\frac{\partial}{\partial y}}

\newcommand{\pr}[2][]{\mathbb{P}#1\( #2\)}

\title{Scaling limits of series-parallel graphs with both vertex and edge counts}
\author{Mihyun Kang, Z\'ephyr Salvy, Benedikt Stufler, Ronen Wdowinski}
\date{}

\newcommand{\Addresses}{{
  \bigskip
  \footnotesize

  Mihyun Kang, \textsc{Institute of Discrete Mathematics, Graz University of Technology, Steyrergasse 30, 8010 Graz, Austria.} \texttt{kang@math.tugraz.at}

  \medskip

  Z\'ephyr Salvy, \textsc{TU Wien, Institute of Discrete Mathematics and Geometry, Wiedner Hauptstrasse 8-10, A1040 Vienna, Austria.} \texttt{zephyr.salvy@tuwien.ac.at}

  \medskip

  Benedikt Stufler, \textsc{TU Wien, Institute of Discrete Mathematics and Geometry, Wiedner Hauptstrasse 8-10, A1040 Vienna, Austria.} \texttt{benedikt.stufler@tuwien.ac.at}

  \medskip

  Ronen Wdowinski, \textsc{Institute of Discrete Mathematics, Graz University of Technology, Steyrergasse 30, 8010 Graz, Austria.} \texttt{wdowinski@math.tugraz.at}
}}

\begin{document}

\begin{abstract}
We study uniformly random connected vertex-rooted labelled series-parallel graphs conditioned to have both a prescribed number of vertices and a prescribed number of edges. More precisely, we consider such graphs with $n$ vertices and $m_n=\mu n+O(\sqrt{n})$ edges, where $\mu\in(1,2)$ is fixed. Using a representation in terms of block-decorated $2$-type Bienaymé trees, together with a suitable two-parameter exponential tilt of the offspring distribution, we establish several limit theorems for this model.

First we prove logarithmic upper bounds, in probability, for the numbers of vertices and edges in the largest blocks and for the maximum degree. Next we identify the local weak limit of the graphs after forgetting vertex labels. Finally, we prove that, after rescaling graph distances by $\sqrt n$, the associated rooted measured metric spaces converge in distribution to the Brownian Continuum Random Tree in the Gromov--Hausdorff--Prokhorov topology. This convergence also yields limit theorems for the heights and diameters, including convergence of all positive moments.
\end{abstract}

\maketitle

\section{Introduction}

The theory of random graphs was initiated by Erd\H{o}s and R\'enyi in their foundational papers \cite{ER59, ER60}, in which they showed a phase transition in the size and structure of connected components. Since then, various random graph models have been introduced and investigated. Erd\H{o}s and R\'enyi introduced the uniform random graph model $G(n,m)$, that is, a graph chosen uniformly at random from all graphs with $n$ vertices and $m$ edges. As $m=m_n$ varies with $n$ and $n\to\infty$, it is common to study the typical values of graph parameters and their phase transitions during the \emph{evolution} of $G(n,m)$.

The study of random \emph{planar} graphs has also attracted considerable interest and was pioneered by McDiarmid, Steger, and Welsh \cite{MSW2005}. This is partly motivated by successful work on \emph{planar maps}, which are connected planar graphs equipped with a proper embedding on the $2$-dimensional sphere. In seminal papers \cite{Tut1962, Tut1963}, Tutte obtained closed enumerative formulae for various families of planar maps, initiating decades of research on their enumeration. A major breakthrough in the enumerative theory of \emph{planar graphs} was achieved by Gim\'enez and Noy \cite{GN09}, who determined asymptotic estimates for the number of labelled planar graphs with $n$ vertices. This led to further studies of the model $P(n)$, in which a graph is chosen uniformly at random from all planar graphs with $n$ vertices (see in particular the survey of Noy \cite{Noy-ICM2014}). Subsequently, Kang and {\L}uczak \cite{KL2012} studied the model $P(n,m)$, in which a graph is chosen uniformly at random among all planar graphs with $n$ vertices and $m$ edges.

The effect of prescribing the number of edges has been investigated by Panagiotou \cite{Pan09}. In a general analytic framework, he established a dichotomy for random graphs with a fixed number of vertices and edges: depending on the edge density, the largest block either has logarithmic size or contains a linear number of vertices. In particular, he showed that uniformly random connected \emph{series-parallel graphs} with $n$ vertices and $m=\lfloor\mu n\rfloor$ edges, where $\mu\in(1,2)$, have logarithmically bounded largest blocks with high probability (\cite[Theorem~1 and Corollary~2]{Pan09}). Interestingly, the same work also provides an example of a graph class for which the block structure undergoes a phase transition as the prescribed edge density varies, which illustrates that prescribing the edge density can have a substantial influence on the global structure of random graphs.

In the present paper, we consider the class of series-parallel graphs throughout the full range $\mu\in(1,2)$, allowing the number of edges to fluctuate within a window of order $\sqrt{n}$ around $\mu n$. A graph is called \emph{series-parallel} (SP) if it does not contain $K_4$ as a minor. Equivalently, the class $\SPclass$ of \serpar graphs can be described through iterative applications of series and parallel compositions, which we recall in \cref{sec:sp}. Series-parallel graphs form a non-trivial subclass of planar graphs whose structural and enumerative properties make them particularly amenable to probabilistic analysis, and they provide a natural first model to study before tackling the more complex class of planar graphs.

The enumerative theory of series-parallel graphs is well-developed. Bodirsky, Gim\'enez, Kang, and Noy \cite{BGKN07} derived generating-function identities and asymptotic estimates for the numbers of labelled series-parallel graphs with prescribed numbers of vertices and edges. More generally, Drmota, Fusy, Kang, Kraus, and Ru\'e \cite{DFKKR11} developed a unified analytic framework for the asymptotic study of (one-parameter) subcritical graph classes, including series-parallel graphs. Drmota, Gim\'enez, and Noy studied the maximum degree of series-parallel graphs with $n$ vertices \cite{DGN11b}.

The class $\SPclass$ of \serpar graphs is both \emph{block-stable} and \emph{subcritical} \cite{DFKKR11}. Block-stability means that a graph belongs to $\SPclass$ if and only if all its blocks belong to $\SPclass$. Subcriticality is an analytic condition on the generating functions associated with the block decomposition. In the usual single-parameter model, subcriticality implies logarithmic upper bounds on the size of the largest block under standard regularity assumptions \cite[Theorem~3.1]{DN13}. In the present two-parameter model, we establish analogous logarithmic bounds.

\begin{figure}
\begin{center}
\includegraphics[width=16cm]{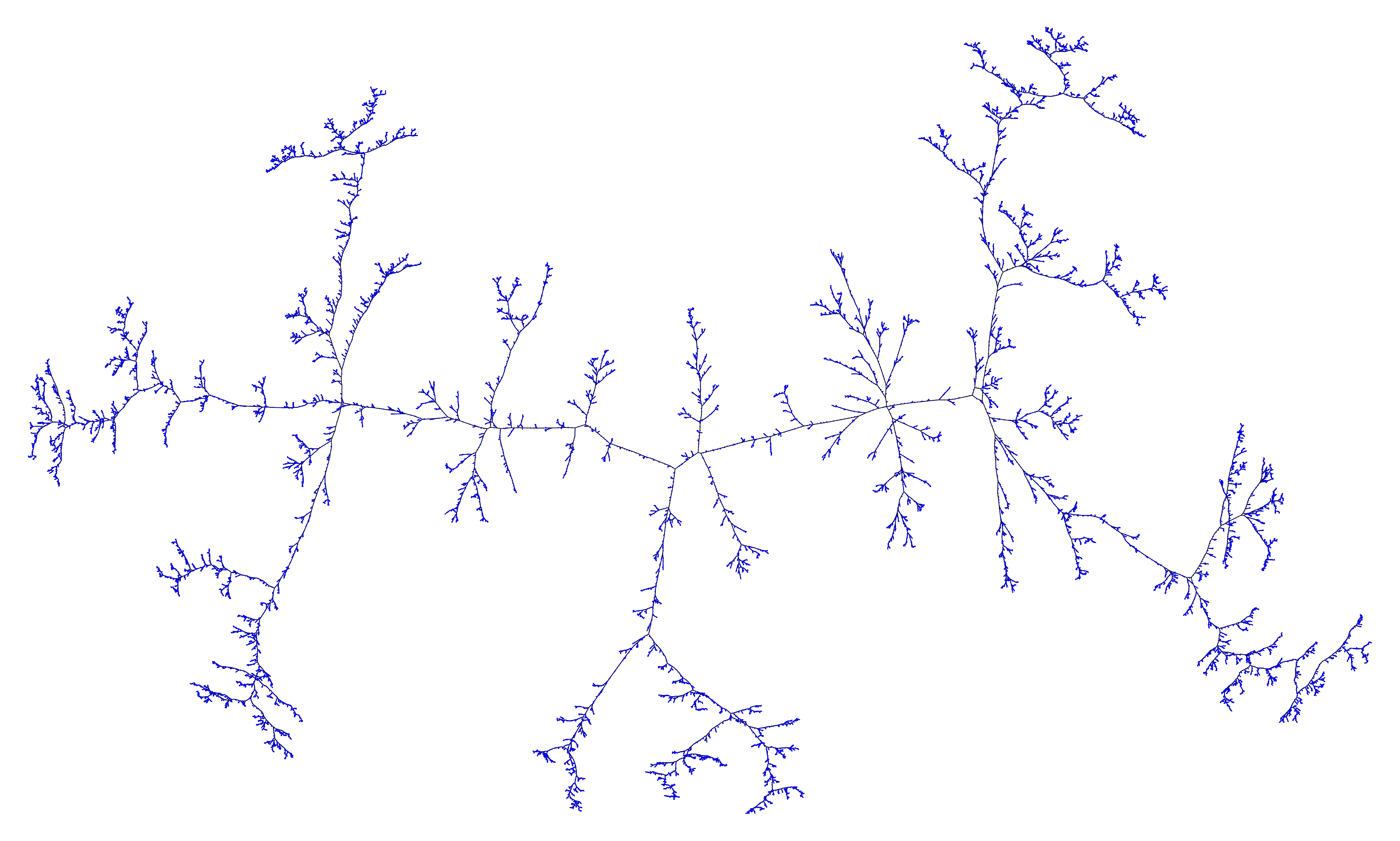}
\end{center}
\caption{Approximation of the Brownian tree by a binary tree of size approximately $65\ 000$.}
\label{fig:brownian-tree}
\end{figure}

From a probabilistic perspective, the recursive structure of subcritical graph classes has proven particularly useful for establishing scaling limits. Panagiotou, Stufler, and Weller \cite{3graphCRT} established scaling-limit results for random graphs from subcritical classes using branching-process representations. In particular, in the single-parameter setting, appropriately rescaled graph distances converge to those of the Brownian Continuum Random Tree (CRT) in the Gromov--Hausdorff--Prokhorov (GHP) topology (see \cref{fig:brownian-tree} for a simulation of the CRT). Stufler \cite{Stufler-survey-2020} provides a comprehensive account of probabilistic limit theorems for random tree-like discrete structures.

Although the enumeration of labelled series-parallel graphs with prescribed numbers of vertices and edges is well understood, the corresponding probabilistic theory is less developed. In particular, the scaling-limit results for subcritical graph classes mentioned above concern models conditioned on the number of vertices, without simultaneously prescribing the number of edges. The aim of this paper is to extend this probabilistic approach to the two-parameter setting.

\subsection{Overview of the main results}
Let $\mathcal{C}^\bullet_{n,m}$ denote the class of connected vertex-rooted labelled series-parallel graphs with $n$ vertices and $m$ edges, and let $\C^\bullet_{n,m}$ be a uniformly random element of this class. We consider integer sequences of the form
\begin{equation}
\label{eq:intro-edge-density}
m_n=\mu n+O(\sqrt{n}),\qquad n\to\infty,
\end{equation}
where $\mu\in(1,2)$ is fixed. This is the natural interior range of edge densities for connected series-parallel graphs, since every such graph with at least two vertices satisfies
\[n-1\leq m\leq 2n-3.\]
Our goal is to determine the typical structural and metric properties of $\C^\bullet_{n,m_n}$ as $n\to\infty$.

First, we establish logarithmic upper bounds, in probability, for the numbers of vertices and edges in the largest blocks of $\C^\bullet_{n,m_n}$ (\cref{th:size-blocks}). We also show that its maximum degree is logarithmically bounded in probability (\cref{th:max-degree}).

Next, we identify the local weak limit of $(\C^\bullet_{n,m_n},r_n)$ with root $r_n$ after forgetting vertex labels. More precisely, we construct an infinite rooted unlabelled graph $(\hat{\mathcal{C}}_\mu^{(\infty)},r_\infty)$ and show that
\[(\C^\bullet_{n,m_n},r_n)\xrightarrow[n\to\infty]{(d)}(\hat{\mathcal{C}}_\mu^{(\infty)},r_\infty)\]
in the local topology (\cref{thm:local-limit-main}). The limiting graph is constructed from an infinite block-decorated tree with a distinguished infinite spine: decorations along the spine follow a size-biased distribution, whereas decorations away from the spine follow the original distribution.

Finally, we establish convergence of the associated rooted measured metric spaces, after rescaling graph distances by $\sqrt{n}$, to the Brownian CRT in the GHP topology.
More precisely, the scaling constant depends on the prescribed edge density $\mu$ and is given by
\[\kappa_\mu:=\frac{\sigma_\mu}{2\eta_\mu},\]
where $\sigma_\mu$ is related to the variance of the tilted offspring distribution and $\eta_\mu$ is the expected distance across a size-biased pointed block. We refer to \cref{thm:scaling-limit-main} for the precise definitions and the convergence statement. The tools used to prove the scaling limit also give convergence in distribution of the rescaled heights and diameters, together with convergence of all their positive moments (\cref{cor:height-diameter}).

\subsection{Proof strategy}

Our approach is based on the block decomposition of connected series-parallel graphs and its representation by a decorated $2$-type Bienaym\'e tree\footnote{Also called \emph{Galton--Watson tree} or \emph{Bienaymé--Galton--Watson tree}, we adopt the change of notation proposed by Addario-Berry, Brandenberger, Hamdan, and Kerriou \cite{ABBHK22}.}, in the spirit of Panagiotou, Stufler, and Weller \cite{3graphCRT}. The two types of vertices in this tree have a natural interpretation: type-$1$ vertices correspond to graph vertices, whereas type-$2$ vertices correspond to graph edges. In particular, a graph with $n$ vertices and $m$ edges corresponds to a tree with $n$ type-$1$ vertices and $m$ type-$2$ vertices. The type-$1$ children of a tree vertex represent the non-root vertices introduced by its block decoration, while its type-$2$ children record the edges in that decoration.

The simultaneous conditioning on these two counts introduces an additional difficulty compared with the single-parameter setting. To overcome it, we introduce a two-parameter exponential tilting of the offspring distribution. The parameters of the tilt are chosen so that the expected numbers of type-$1$ and type-$2$ children are respectively $1$ and $\mu$. This provides a suitable critical branching-process representation for the prescribed edge density.

The conditioned-tree convergence theorem of \cite[Theorem~1.6]{ABBST25} supplies the scaling limit for the block-decorated tree. The main additional ingredients here are the two-parameter tilt, the local limit estimate for the simultaneous conditioning, and the quantitative comparison between graph distances and distances in the decorated tree.

\subsection{Outline} In \cref{sec:preliminaries}, we introduce the combinatorial preliminaries and generating functions for series-parallel graphs. In \cref{sec:cv-metric-spaces}, we introduce notions of convergence of metric spaces. In \cref{sec:block-decorated}, we construct the block-decorated tree representation and establish the appropriate tilted branching-process law. We then prove logarithmic upper bounds on block sizes and maximum degrees in \cref{sec:block-sizes}, and identify the local weak limit in \cref{sec:local-limit}. Finally, \cref{sec:scaling-limit,sec:height-diameter} establish the Gromov--Hausdorff--Prokhorov scaling limit and the convergence of height and diameter moments.

\section{Combinatorial preliminaries}
\label{sec:preliminaries}
\subsection{Notation}
The set of natural numbers is written as $\N \coloneqq \{0, 1, 2, \dots\}$. For $n\in \N$, $p\in\N$, $k_1,\dots,k_p \in\N$ such that $\sum_{i=1}^p k_i = n$, a \emph{multinomial coefficient} is defined as
\[\binom{n}{k_1,\dots,k_p} \coloneqq \frac{n!}{k_1! \cdots k_p!}.\]
By convention, $0!=1$. For a sequence $(A_n)_{n\in\N}$ of random variables and a positive sequence $(a_n)$, one writes $A_n=O_\mathbb{P}(a_n)$ to mean that, for all sequences $(u_n)$ of positive numbers that tend to $+\infty$,
\[\pr{|A_n|\leq a_n u_n} \xrightarrow[n\to\infty]{} 1.\]
We also use standard Landau notation (e.g., $O(\cdot), \Theta(\cdot)$) in the non-probabilistic setting.

By convention, we use an apostrophe to denote derivative of a bivariate function $A(x,y)$ with respect to the first variable $A'(x,y) \coloneq \partialx A(x,y)$.

\subsection{Labelled graph classes}
\label{subsec:graph-defin}
An object of size $n$ is said to be \emph{well-labelled} if its collection of labels is exactly the elements of the integer interval $[1,n] \coloneqq \{1, 2, \ldots, n\}$. When relabelling one or several objects with labels, the relabelling is said to be \emph{consistent} if it preserves the order relations among labels (for more information, see, e.g., \cite[II.2]{flajolet_sedgewick_2009}). The elements of a labelled combinatorial class are always well-labelled. The \emph{size} of such an element is its number of labelled atoms.

All graphs considered in this paper are vertex-labelled and simple. For a graph $\g$, let $V(\g)$ (resp. $E(\g)$) denote its set of vertices (resp. edges) and $v(\g)$ (resp. $e(\g)$) denote its number of vertices (resp. edges). The graphs are vertex-labelled with labels ranging from $1$ to $v(\g)$.

A \emph{rooted} graph $(\g,r)$ is a pair of a graph $\g$ and a distinguished vertex $r$. A \emph{derived} graph $\g'$ is a graph with one unlabelled vertex, where the other vertices are labelled with a number between $1$ and $v(\g')-1$.

A graph is called \emph{$2$-connected} if it remains connected after the deletion of any single vertex. A \emph{block} of a graph is a maximal $2$-connected subgraph. By convention, we also regard each bridge as a block consisting of a single edge and its endpoints. The class $\SPclass$ of series-parallel (SP) graphs is \emph{block-stable}: a graph belongs to $\SPclass$ if and only if all its blocks belong to $\SPclass$. Indeed, this follows from the characterization of \serpar graphs by the exclusion of $K_4$ as a minor, since $K_4$ is $2$-connected (see \cite[\S 2.2]{DFKKR11}).

It is well-known that every connected graph can be uniquely decomposed into maximal $2$-connected subgraphs, called \emph{blocks}, which can overlap in at most one vertex (see e.g., \cite{diestel2025graph, harary1969}). We consider a single edge to be $2$-connected, but not a single vertex.

Define
\begin{equation}
\label{eq:def-LV-LE}
L_V(\g)=\max_{\b\text{ a block of }\g}v(\b),
\qquad
L_E(\g)=\max_{\b\text{ a block of }\g}e(\b).
\end{equation}
Also let $\Delta(\g)$ denote the maximum degree of $\g$. For a rooted graph $(\g,r)$, we define its \emph{height} and \emph{diameter} respectively by
\[H(\g):=\max_{v\in V(\g)}d_\g(r,v),\qquad D(\g):=\max_{u,v\in V(\g)}d_\g(u,v).\]

By convention, we use the letter $\g$ for graphs, $\c$ for connected graphs, and $\b$ for $2$-connected graphs. In particular, $\mathcal{C}_n^\bullet$ and $\mathcal{C}^\bullet_{n,m}$ denote the classes of connected rooted labelled \serpar graphs with $n$ vertices and with $n$ vertices and $m$ edges, respectively. We write $\C_n^\bullet$ and $\C^\bullet_{n,m}$ for uniformly random elements of these classes. In general, we denote random objects by boldface capital letters.

\subsection{Series-parallel graphs}\label{sec:sp}
\begin{figure}
\begin{center}
\includegraphics[height=0.4\textwidth]{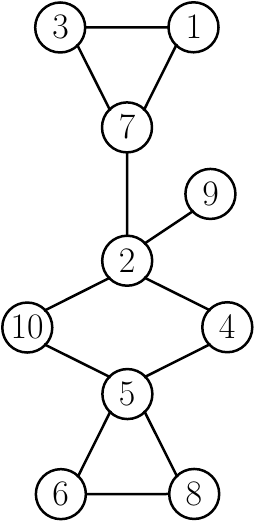}
\end{center}
\caption{A (simple labelled) connected series-parallel graph.}
\label{fig:sp-graph}
\end{figure}

A graph is called a \emph{series-parallel (SP) graph} if it does not contain $K_4$ as a minor (or equivalently it does not contain a subdivision of $K_4$). An example is shown in \cref{fig:sp-graph}. Therefore, by Kuratowski's theorem, \serpar graphs are planar. We denote the class of \serpar graphs by $\SPclass$.

Equivalently, a \emph{connected series-parallel graph} is a graph that can be obtained from a sequence of the following two operations, starting from (several copies of) bipointed trees (the pointed vertices are denoted by $0$ and $\infty$), and ending by forgetting the pointing:
\begin{description}
    \item[Series composition] two bipointed graphs are joined by identifying the $0$ vertex of the first graph with the $\infty$ vertex of the second graph. The two remaining pointed vertices give the bipointing of the resulting graph;
    \item[Parallel composition] two bipointed graphs are joined by identifying their corresponding pointed vertices. The resulting network has the same two pointed vertices;
\end{description}
Then a \emph{series-parallel (SP) graph} can be defined as a graph whose connected components are all connected series-parallel graphs.

\subsection{Series-parallel networks}

\begin{figure}
  \centering
  \begin{minipage}[c]{0.45\textwidth}
    \centering
    \includegraphics[width=0.8\textwidth]{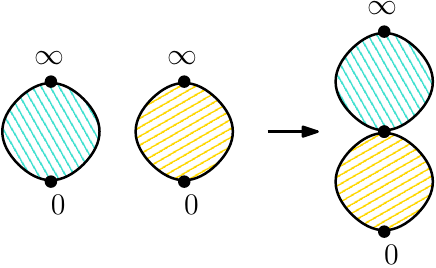}
  \end{minipage}
  \quad
  \begin{minipage}[c]{0.45\textwidth}
    \centering
    \includegraphics[width=0.8\textwidth]{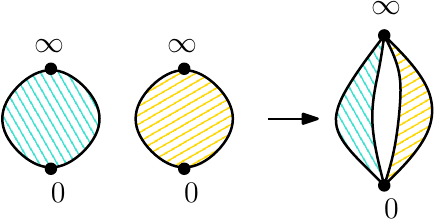}
  \end{minipage}
  \caption{Series composition (left) and parallel composition (right) of two networks.}
  \label{fig:series-parallel-composition}
\end{figure}

We introduce the auxiliary notion of a \emph{series-parallel network}. A \emph{(series-parallel) network} is a connected graph with two distinguished, unlabelled vertices, called its \emph{poles} (usually represented with $0$ or $\infty$), such that the multigraph obtained by adding an edge between the poles is a $2$-connected \serpar graph. The added edge is not considered part of the network itself. The poles may already be adjacent in the network. Equivalently, a connected bipointed graph is an \serpar network if it can be obtained from a sequence of these two operations (see \cref{fig:series-parallel-composition}):
\begin{description}
    \item[Series composition] two networks are joined by identifying the $0$ pole of the first network with the $\infty$ pole of the second network. The two remaining poles become the poles of the resulting network;
    \item[Parallel composition] two networks are joined by identifying their corresponding poles. The resulting network has the same two poles;
\end{description}
starting from (several copies of) a bipointed edge.

Every \serpar network is either a single-edge network, a \emph{series network}, or a \emph{parallel network}. A series network is obtained by composing a network in series with either a single-edge network or a parallel network, introducing a new internal vertex at the junction. A parallel network consists of an unordered collection of at least two series networks whose corresponding poles are identified, with the possibility of including the single edge $\mathcal{E}$ directly between the poles. Throughout the network decomposition, the poles are not counted as labelled vertices; the variable $x$ marks only the internal vertices, while $y$ marks the edges. We denote by $\mathcal{E}$ the class containing only the network consisting of a single edge between its poles, whose generating function is therefore $y$. More precisely, the standard decomposition grammar is
\begin{align*}
\mathcal{N} &= \mathcal{E}+\mathcal{S}+\mathcal{P},\\
\mathcal{S} &= \mathcal{N}\cdot\mathcal{X}\cdot(\mathcal{E}+\mathcal{P}),\\
\mathcal{P} &= \mathcal{E}\cdot\Set_{\geq 1}(\mathcal{S}) +\Set_{\geq 2}(\mathcal{S}).
\end{align*}
Here, $\mathcal{N}$, $\mathcal{S}$, and $\mathcal{P}$ denote the classes of \serpar networks, series networks, and parallel networks, respectively, and $\mathcal{X}$ marks an internal vertex. The notation $\Set_{\geq k}$ denotes an unordered set containing at least $k$ elements. The decomposition is disjoint and unambiguous; see \cite[\S 6.3]{DFKKR11} for details. Also let $\mathcal{C}$ denote the class of connected \serpar graphs and let $\mathcal{B}$ denote the class of $2$-connected \serpar graphs.

Writing $N(x,y)$, $S(x,y)$, and $P(x,y)$ for the corresponding bivariate EGFs, the decomposition grammar yields
\begin{align*}
N(x,y)&=y+S(x,y)+P(x,y),\\
S(x,y)&=xN(x,y)(y+P(x,y)),\\
P(x,y)&=y\(\exp(S(x,y))-1\)+\exp(S(x,y))-S(x,y)-1.
\end{align*}
Eliminating $S$ and $P$ gives
\begin{equation}
\label{eq:eq-N}
\log\(\frac{1+N(x,y)}{1+y}\)
=\frac{xN(x,y)^2}{1+xN(x,y)},
\end{equation}
which is obtained in \cite[Lemma 2.3]{BGKN07}.

\subsection{Generating functions}

Let $b_{n,m}$, $c_{n,m}$, and $c^\bullet_{n,m}$ respectively denote the number of $2$-connected, connected, and connected rooted \serpar graphs with $n$ vertices and $m$ edges, and let
\begin{equation*}
    B(x,y) \coloneqq \sum_{n,m} b_{n,m} \frac{x^n}{n!} y^m, \  C(x,y) \coloneqq \sum_{n,m} c_{n,m} \frac{x^n}{n!} y^m, \  C^\bullet(x,y) \coloneqq x  C'(x,y) = \sum_{n,m} c^\bullet_{n,m} \frac{x^n}{n!} y^m
\end{equation*}
denote the corresponding bivariate exponential generating functions (EGFs).

By \cite[Lemma 2.3]{BGKN07}, it holds that
\begin{equation}
\label{eq:B-N}
    B(x,y) = \frac{1}{2}\log(1+xN(x,y)) - \frac{xN(x,y)\(x^2N^2(x,y) + xN(x,y) + 2 - 2x\)}{4\(1+xN(x,y)\)}.
\end{equation}
From \cref{eq:eq-N} we have
\[N'(x,y) = \frac{N(x, y)^{2} \(1+N(x,y)\)}{1 - x N(x,y)^2(2 + x N(x,y)) },\]
which, together with \cref{eq:B-N}, gives
\begin{equation}
\label{eq:Bx-N}
B'(x,y) = \frac{x N(x,y) \(2 - x N(x,y)^{2}\)}{2 (1+ x N(x,y))}
\end{equation}
and
\begin{equation}
\label{eq:Bxx-N}
B''(x,y) = -\frac{\(x^{3} N(x,y)^{5} +x^{2}N(x,y)^{4} -2 x^{2} N(x,y)^{3}-4 x N(x,y)^{2}+2\) N(x,y)}{2 \(x^{2} N(x,y)^{3}+2 x N(x,y)^{2}-1\) \(x N(x,y)+1\)}.
\end{equation}
Moreover, \cref{eq:eq-N} also gives
\[\frac{\partial}{\partial y}N(x,y)=-\frac{\(1+N(x,y)\) \(x N(x,y)+1\)^{2}}{\(1+y \) \(N(x,y)^{3} x^{2}+2 x N(x,y)^{2}-1\)}.\]
Together with \cref{eq:Bx-N}, this gives
\begin{equation}
\label{eq:Bxy-N}
\partialy B'(x,y) = \frac{\(2 x^{2} N(x,y)^{3} +3 x N(x,y)^{2}-2\) x \(1+N(x,y)\)}{2 \(1+y \) \(x^{2} N(x,y)^{3} +2 x N(x,y)^{2}-1\)}.
\end{equation}

\subsection{Block-stable equation and singularity analysis}
Recalling that the class of series-parallel graphs is  \emph{block-stable}, the generating function $C^\bullet(x,y)$ satisfies (see, e.g., by Robinson \cite[Theorem 4]{Rob70})
\begin{equation}
\label{eq:block-stable}
    C^\bullet(x,y) = x \exp\(B'(C^\bullet(x,y), y) \).
\end{equation}
Let $\Phi$ denote the class $\Set \circ \mathcal{B}'$, with generating function
\begin{equation}
\label{eq:def-Phi}
\Phi(x,y) = \sum_{n=0}^\infty \sum_{m=0}^\infty \frac{\phi_{n,m}}{n!} x^n y^m \coloneqq \exp(B'(x,y)).
\end{equation}

Let $R(y)$ denote the radius of convergence of $B(\cdot,y)$. Since differentiation does not change the radius of convergence of a power series with positive finite radius, $R(y)$ is also the radius of convergence of $B'(\cdot,y)$ and therefore of $\Phi(\cdot,y)$. By \cite[Lemma~2.4]{BGKN07}, for every $y>0$, it holds that the singular expansion of $B'(x,y)$ at $R(y)$ is
\[B'(x,y)=A_0(y)+A_1(y)\(1-\frac{x}{R(y)}\)^{1/2}+O\(\(1-\frac{x}{R(y)}\)\).\]
Consequently,
\[\Phi(z,y) = \exp(A_0(y))\(1 + A_1(y)\(1-\frac{z}{R(y)}\)^{1/2} + O\(\(1-\frac{z}{R(y)}\)\)\).\]
Thus, there exists a constant $c>0$ such that, as $n\to\infty$,
\begin{equation}
\label{eq:asympt-coeff-Phi}
[z^n]\Phi(z,y) \sim c n^{-3/2} R(y)^{-n}.
\end{equation}

\section{Convergence of metric spaces}
\label{sec:cv-metric-spaces}
\subsection{Local weak convergence}
We study convergence in the local topology on rooted unlabelled locally finite graphs, which is commonly referred to as \emph{local weak convergence}. In the setting of uniformly rooted finite graphs considered here, this convergence is also known as \emph{Benjamini--Schramm convergence}.

For a locally finite rooted graph $(\g,r)$ and $k\in\N$, let $B_k(\g,r)$ denote the rooted subgraph induced by all vertices at graph distance at most $k$ from the root $r$.

The local topology on locally finite unlabelled 
rooted graphs is the topology in which a sequence $(\g_n,r_n)$ converges to $(\g,r)$ if, for every $k\in\N$, there exists $n_0(k)$ such that
\[B_k(\g_n,r_n)\cong B_k(\g,r)\]
for all $n\geq n_0(k)$, where $\cong$ denotes root-preserving graph isomorphism.

For random rooted graphs, convergence in distribution in the local topology is equivalent to requiring that, for every $k\in\N$ and every finite unlabelled rooted  graph $\g$,
\[\pr{B_k(\mathbf{G}_n,r_n)\cong \g} \xrightarrow[n\to\infty]{} \pr{B_k(\mathbf{G},r)\cong \g}.\]

We also use the local topology on rooted unlabelled $2$-type trees. In this case, rooted isomorphisms are required to preserve vertex types.

\subsection{Extended-fringe topology}
Stufler introduced the extended-fringe topology to study the local structure of a tree viewed from a uniformly chosen vertex \cite[\S2.2]{Stu22b}.

Let $\t$ be a locally finite rooted plane tree (whose vertices have a finite number $K$ of types). For a vertex $v\in  V(\t)$, its \emph{fringe subtree}, denoted by $f(\t,v)$, is the subtree of $\t$ induced by $v$ and all its descendants, rooted at $v$ and endowed with the inherited ordering and vertex types.

Let $u\in V(\t)$ be a marked vertex. The path from $u$ to the root $r$ of $\t$ is called the \emph{ancestral spine}. For $k\geq0$, let $f^{[k]}(\t,u)$ denote the fringe subtree rooted at the $k$-th ancestor of $u$, with the vertex corresponding to $u$ marked. In particular, $f^{[0]}(\t,u)$ is the usual fringe subtree rooted at $u$. If the $k$-th ancestor does not exist, we set $f^{[k]}(\t,u)$ equal to a fixed placeholder. We call $f^{[k]}(\t,u)$ the $k$-th \emph{extended fringe subtree} of $(\t,u)$.

We also consider marked plane trees with an infinite ancestral spine, that is, trees in which the marked vertex has infinitely many ancestors and every extended fringe subtree is finite. Let $\mathfrak{T}_i$ be their collection, and let $\mathfrak{T}_f$ be the collection of finite marked $K$-type plane trees (\emph{i.e.}, the analogous of $\mathfrak{T}_i$ for trees with a finite spine). Let
\[\mathfrak{T} = \mathfrak{T}_f \cup \mathfrak{T}_i.\]
For $(\t_1,u_1),(\t_2,u_2)\in\mathfrak{T}$, define
\[d_{\mathfrak T}((\t_1,u_1),(\t_2,u_2)) =
\begin{cases}
2 & f^{[0]}(\t_1,u_1)\neq f^{[0]}(\t_2,u_2)\\
2^{-\sup\{k\geq0:f^{[k]}(\t_1,u_1)=f^{[k]}(\t_2,u_2)\}}& \text{otherwise},
\end{cases}\]
where equality is understood up to type-preserving plane-tree isomorphism preserving the marked vertex, and $2^{-\infty}:=0$.

The metric $d_{\mathfrak T}$ induces the \emph{extended-fringe topology}. In particular, a sequence of marked trees converges in this topology if and only if, for every fixed $k\geq0$, its $k$-th extended fringe subtree eventually agrees with that of the limiting marked tree. We refer to \cite[\S2.2]{Stu22b} for further details on this topology and its properties.

\subsection{Gromov--Hausdorff--Prokhorov distance}
Let $X$ and $Y$ be non-empty sets. A \emph{correspondence} between $X$ and $Y$ is a subset $C\subseteq X\times Y$ such that both coordinate projections are surjective. For rooted sets with respective roots $r_X$ and $r_Y$, we consider only correspondences satisfying $(r_X,r_Y)\in C$. We denote the set of these correspondences by $\Corr(X,Y)$.

Given compact rooted metric spaces $(X,r_X,d_X)$ and $(Y,r_Y,d_Y)$, the \emph{distortion} of a correspondence $C\in\Corr(X,Y)$ is
\[\dis(C;d_X,d_Y):=\sup\left\{\left|d_X(x,\widetilde x)-d_Y(y,\widetilde y)\right|:\ (x,y),(\widetilde x,\widetilde y)\in C\right\}.\]
The \emph{rooted Gromov--Hausdorff distance} between isometry classes of compact rooted metric spaces is
\[d_{\GH}\((X,r_X,d_X),(Y,r_Y,d_Y)\)
:=\frac12\inf\left\{\dis(C;d_X,d_Y):C\in\Corr(X,Y)\right\}.\]

Now let $(X,r_X,d_X,\nu_X)$ and $(Y,r_Y,d_Y,\nu_Y)$ be compact rooted metric spaces equipped with probability measures $\nu_X$ and $\nu_Y$. A \emph{coupling} of $\nu_X$ and $\nu_Y$ is a probability measure $\gamma$ on $X\times Y$ whose marginals are $\nu_X$ and $\nu_Y$. We denote the set of all such couplings by $\mathrm{Coupl}(\nu_X,\nu_Y)$. The \emph{rooted Gromov--Hausdorff--Prokhorov distance} is
\begin{align*}
&d_{\GHP}\((X,r_X,d_X,\nu_X),(Y,r_Y,d_Y,\nu_Y)\)\\
&:=\inf\left\{\max\(\frac12\dis(C;d_X,d_Y),\,\gamma\((X\times Y)\setminus C\)\):
C\in\Corr(X,Y),\ \gamma\in\mathrm{Coupl}(\nu_X,\nu_Y)\right\}.
\end{align*}

\subsection{Continuum Random Tree} We briefly recall the definition of the \emph{Brownian Continuum Random Tree} (CRT) introduced by Aldous \cite{Ald91_CRT1,CRTII,CRT}. A simulation is shown in \cref{fig:brownian-tree}. Let $\e=(\e(t))_{t\in[0,1]}$ be a standard Brownian excursion. Define the pseudo-metric
\[d_\e(s,t) := \e(s)+\e(t) -2\min_{u\in[s\wedge t,s\vee t]}\e(u).\]
Let $\sim_\e$ be the equivalence relation induced on $[0,1]$ by this pseudo-metric and define
\[\mathcal{T}_\e=[0,1]/\sim_\e.\]
The pseudo-metric $d_\e$ can be transferred into a metric $d_{\mathcal{T}_\e}$ on $\mathcal{T}_\e$. The root of $\mathcal{T}_\e$ is the equivalence class $r_\e$ of $0$ and denote by $\nu_\e$ the push-forward on $\mathcal{T}_\e$ of the Lebesgue measure on $[0,1]$. The CRT is the pointed measured metric space
\[\CRT.\]

Its height $H(\mathcal{T}_\e)$ and diameter $D(\mathcal{T}_\e)$ are known to satisfy
\[H(\mathcal{T}_\e) =\sup_{0\leq t\leq 1}\e(t)\]
and
\[D(\mathcal{T}_\e) =\sup_{0\leq s\leq t\leq 1}d_\e(s,t) =\sup_{0\leq s\leq t\leq 1} \(\e(s)+\e(t)-2\min_{s\leq u\leq t}\e(u)\).\]
Moreover, the distributions of the height and the diameter  are well-known (see, e.g., \cite[Section~2.4]{3graphCRT}). For every $x>0$, it holds that
\begin{equation}
\label{eq:crt-height-distribution}
\pr{H(\mathcal{T}_\e)>x} = 2\sum_{k=1}^{\infty} (4k^2x^2-1)\exp(-2k^2x^2)
\end{equation}
and
\begin{equation}
\label{eq:crt-diameter-distribution}
\pr{D(\mathcal{T}_\e)>x} = \sum_{k=1}^{\infty}(k^2-1)\(\frac{2}{3} k^4x^4-4k^2x^2+2\) \exp(-k^2x^2/2).
\end{equation}
In particular,
\begin{equation}
\label{eq:crt-height-diameter-expectations}
\E{H(\mathcal{T}_\e)} =\sqrt{\frac{\pi}{2}}, \qquad \E{D(\mathcal{T}_\e)} =\frac43\sqrt{\frac{\pi}{2}}.
\end{equation}

\section{Block-decorated trees} \label{sec:block-decorated}
In this section, we construct a decorated tree representation of \serpar graphs into $2$-connected components (or blocks), and we find an appropriate tilting of the associated Bienaymé offspring law when we wish to sample these graphs uniformly at random.

\subsection{Construction of block-decorated tree}
Labelle introduced in 1981 the notion of \emph{enriched tree} \cite{Lab81}. Here, we consider a tree construction based on the enriched tree underlying the decomposition of a connected vertex-rooted \serpar graph $\c$ into $2$-connected components. This works for general block-stable graph classes.

\begin{figure}
\begin{center}
\includegraphics[width=1\textwidth]{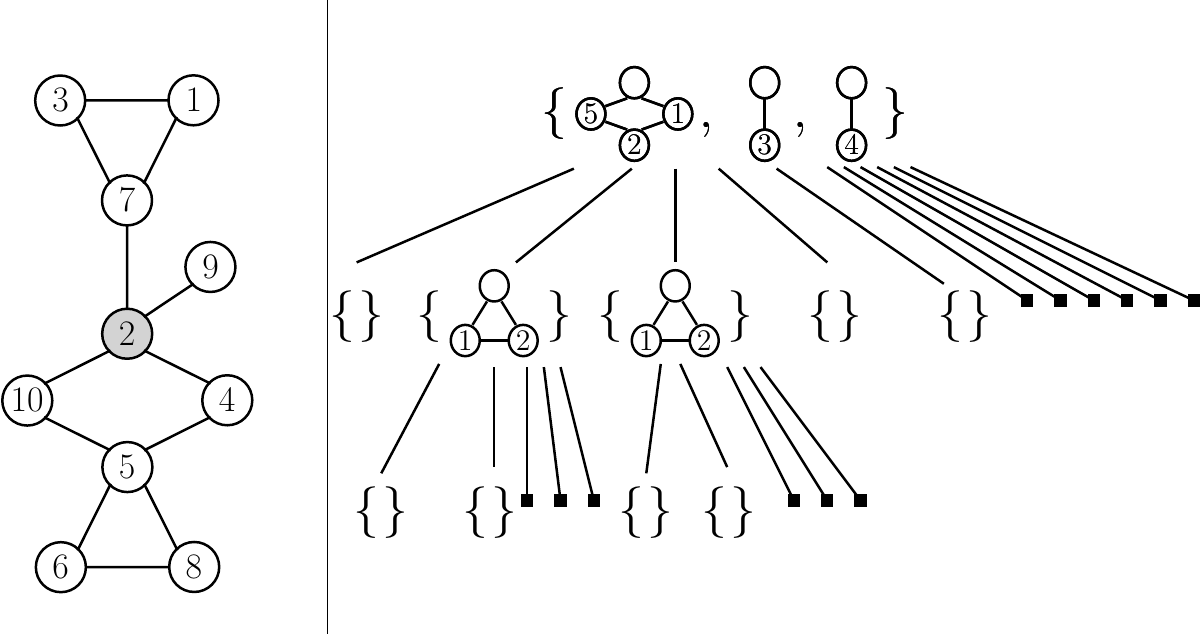}
\end{center}
\caption{The image on the left is a connected labelled rooted planar graph $\c$, with root highlighted in grey. The image on the right is the associated decorated block tree $\TT_\c$.}
\label{fig:block-tree-2}
\end{figure}

Recall the definition of \emph{derived graph} from \cref{subsec:graph-defin}. For $\c\in \cC^\bullet$ (which for ease of presentation is also allowed to be a rooted \emph{derived} graph, \emph{i.e.},~with a root and one unlabelled non-root vertex), we define the \emph{block-decorated tree} $\TT_\c = \(T_\c, \(\varphi^{(\c)}_v : v\in T_\c\)\)$ as the result of the following procedure. In every recursive call on a derived graph, the unlabelled vertex is regarded as an ``external'' vertex. It belongs to the block through which the recursive call was reached.
\begin{enumerate}
    \item Let $r$ be the root of $\c$, and let $\varphi = \{\b'_1, \ldots, \b'_\ell\}$ be the set of derived blocks containing $r$ \emph{and no unlabelled vertex} in $\c$, with the label of the vertex corresponding to $r$ removed. Take a root vertex $r_{\TT}$ of type $1$ in $\TT_\c$ and decorate it with $\varphi$.
    \item For $i \in \{1, \ldots, \ell\}$, we construct a derived graph $\c'_{\b'_i}$ by deleting $r$ from $\c$, keeping the connected component of $\c$ that intersects $\b'_i$, and then adding $r$ back to this subgraph. We consistently relabel the vertices of $\c'_{\b'_i}$, except $r$ which remains unlabelled. For every labelled vertex $v$ of $\b'_i$, we construct the rooted derived graph $\c_{(v)}$ by rooting $\c_{\b'_i}'$ at $v$ (and keeping the unlabelled vertex).
    \item For a vertex $v$ in $\varphi$, in increasing order of label in $\varphi$, let $\t_v := \TT_{\c_{(v)}}$ denote the block-decorated tree on this rooted subgraph with an unlabelled vertex. Add $\t_v$ as the rightmost child of $r_{\TT}$.
    \item For an edge $e$ in $\varphi$, add a type-$2$ child as the rightmost child of $r_{\TT}$.
\end{enumerate}
The result is a $2$-type plane tree in which every type-$1$ vertex is decorated with a member of $\Set \circ \mathcal{B}'$, and every type-$2$ vertex is an undecorated leaf. At each vertex, the type-$1$ children precede the type-$2$ children. Moreover, type-$1$ children correspond to the non-root vertices of the blocks in the decoration, while type-$2$ children correspond to their edges. The ordering of the type-$1$ children is determined by the labels of the corresponding graph vertices. An example of this construction is provided in \cref{fig:block-tree-2}.

\begin{proposition}
For all $\c \in \mathcal{C}^\bullet$, $T_\c$ has $v(\c)$ type-$1$ vertices and $e(\c)$ type-$2$ vertices.
\end{proposition}

The construction can be reversed to recover a connected rooted \serpar graph from its block-decorated tree. For every type-$1$ vertex of the tree, we take the blocks in its decoration and identify all their unlabelled root vertices. We then associate the type-$1$ children with the labelled vertices of these blocks, according to their increasing order of labels, and recursively glue the corresponding subgraphs.

In this way, the root of the tree determines the root of the graph, and the decorations together with the plane ordering determine all identifications between vertices and blocks.

Now, there may be multiple labelled graphs with the same block-decorated tree because our vertex decorations are \emph{well-labellings} (labellings using each of the first few positive integers exactly once), and there are multiple labellings of the original graph $\c$ that result in the same well-labelling of a decoration. However, once we fix both a block-decorated tree and an allocation of the appropriate number of labels to the root of the graph and to the decorated vertices of the tree, one can associate a unique graph. This leads to the following proposition, quantifying the number of labelled connected rooted graphs with the same block-decorated tree. Recall that $\Phi$ is the class $\Set \circ \mathcal{B}'$, with EGF defined in \cref{eq:def-Phi}. Let $\mathcal{T}$ be the class of rooted plane $2$-type trees in which
\begin{itemize}
    \item the root is of type $1$,
    \item vertices of type $1$ are always to the left of vertices of type $2$, and
    \item type-$2$ vertices are all leaves.
\end{itemize}
Let $\mathcal{T}_{n,m}$ be the subclass of $\mathcal{T}$ in which trees have $n$ type-$1$ vertices and $m$ type-$2$ vertices. For $\t\in\mathcal{T}$, let $V_i(\t)$ be the vertices of $\t$ of type $i \in \{1,2\}$. For a vertex $v$ of $\t$, write $\deg_i(v)$ for the number of children of type $i \in \{1,2\}$ of $v$.
\begin{proposition} \label{prop:ways-to-decorate}
Let $\t \in \mathcal{T}$ be a rooted plane tree with $n$ type-$1$ vertices denoted by $v_1,\dots,v_n$. There are
\[\mathrm{dec}(\t) \coloneqq \prod_{i=1}^{n} \phi_{\deg_1(v_i), \deg_2(v_i)}\]
ways to decorate each type-$1$ vertex $v$ of $\t$ with an element of $\Set\circ\mathcal{B}'$ that has $\deg_1(v)$ vertices and $\deg_2(v)$ edges. Moreover, it holds that
\[\left| \left\{ \c\in\cC^\bullet \mid T_{\c} = \t \right\}\right| = \mathrm{dec}(\t) \cdot n \binom{n-1}{\deg_1(v_1),\dots,\deg_1(v_n)}.\]
\end{proposition}

\subsection{Sampling \serpar graphs}
\Cref{eq:block-stable} can readily be translated into Boltzmann samplers for connected \serpar graphs (see \cite{boltzmann_gen,boltzmann-substitution}), which we write explicitly in \cref{algoCbul,algoPhi}.

\begin{multicols}{2}
\begin{algorithm}[H]
    \caption{$\Gamma C^\bullet(x,y)$}
    \label{algoCbul}
    \begin{algorithmic}
    \STATE $z = C^\bullet(x,y)$
    \STATE $\varphi = \Gamma \Phi(z, y)$
    \COMMENT{see \cref{algoPhi}}
    \STATE $n = |\varphi|$
    \FOR{$i=1$ \TO $n$}
    \STATE $\mathfrak{c}_i = \Gamma C^\bullet(x,y)$
    \STATE Attach $\mathfrak{c}_i$ to the $i$-th atom of $\varphi$
    \ENDFOR
    \STATE Attach all the elements of $\varphi$ by merging all the unlabelled vertices
    \STATE Root in its unlabelled root vertex and add a label to it
    \STATE Reshuffle the labels of $\varphi$
    \RETURN $\varphi$
    \end{algorithmic}
\end{algorithm}
\columnbreak
\begin{algorithm}[H]
    \caption{$\Gamma \Phi(z,y)$ for $z\leq R(y)$}
    \label{algoPhi}
    \begin{algorithmic}
    \STATE $k = \operatorname{Poisson}\(B'(z,y)\)$
    \STATE $\b_1,\dots,\b_k =(\Gamma B'(z,y))_{1 \leq i \leq k}$ \COMMENT{$k$ independent calls}
    \STATE $ \varphi = \{\b_1,\dots,\b_k\}$
    \STATE Reshuffle the labels of $\varphi$
    \RETURN $\varphi$
    \end{algorithmic}
\end{algorithm}
\end{multicols}

Recall that $\C^\bullet_{n,m}$ is a uniformly random connected rooted \serpar graph with $n$ vertices and $m$ edges. The Boltzmann sampler shows the following.
\begin{proposition}
Let $\t\in\mathcal{T}$ have $n$ type-$1$ vertices and $m$ type-$2$ vertices. Conditionally on $T_{\C^\bullet_{n,m}} = \t$, the variables $\(\varphi^{(\C^\bullet_{n,m})}_v, v\in V_1(\t)\)$ are independent, and $\varphi^{(\C^\bullet_{n,m})}_v$ is uniformly distributed among elements of $\Phi$ with $\deg_1(v)$ vertices and $\deg_2(v)$ edges.
\end{proposition}

This notion of a block-decorated tree allows us to couple connected \serpar graphs with a Bienaymé tree. For $z,y>0$, we define the following probability that a tree vertex has $j$ type-$1$ children and $k$ type-$2$ children:
\begin{equation}
\label{eq:def-mu}
p_{z,y}(j,k) \coloneqq \frac{\phi_{j,k} \, z^j y^k}{j! \, \Phi(z,y)} \quad \text{for } j,k \in \N.
\end{equation}
We define the law $\mathcal{L}_{z,y}$ on $\mathcal{T}$ as the $2$-type Bienaymé law with reproduction law $p_{z,y}$ for type-$1$ vertices, and with infertile type-$2$ vertices. Define the random couple $(Z^{(z,y)},Y^{(z,y)})$ as distributed according to $p_{z,y}$.

\begin{proposition}
For all $z,y>0$ such that $\Phi(z,y)<\infty$, $T_{\C^\bullet_{n,m}}$ is distributed as $\mathcal{L}_{z,y}$ conditioned to have $n$ type-$1$ vertices and $m$ type-$2$ vertices.
\end{proposition}
\begin{proof}
Let $\t\in\mathcal{T}$ have $n$ type-$1$ vertices, written $v_1,\dots, v_n$, and $m$ type-$2$ vertices. It holds that
\begin{align*}
\pr{T_{\C^\bullet_{n,m}} = \t} &= \frac{\left| \left\{ \c\in\cC^\bullet \mid T_{\c} = \t \right\}\right|}{c^\bullet_{n,m}}\\
&= \frac{1}{{c^\bullet_{n,m}}} \prod_{i=1}^{n} \phi_{\deg_1(v_i), \deg_2(v_i)} \cdot n \binom{n-1}{\deg_1(v_1),\dots,\deg_1(v_n)}\\
&=\frac{n!}{c^\bullet_{n,m}} \prod_{i=1}^n \frac{\phi_{\deg_1(v_i),\deg_2(v_i)}}{\deg_1(v_i)!},
\end{align*}
where the second equality uses \cref{prop:ways-to-decorate}. From the definition of $p_{z,y}$, it follows that
\begin{align*}
\pr{T_{\C^\bullet_{n,m}} = \t} &=\frac{n!}{c^\bullet_{n,m}} \prod_{i=1}^n p_{z,y}(\deg_1(v_i), \deg_2(v_i)) \frac{\Phi(z,y)}{z^{\deg_1(v_i)} y^{\deg_2(v_i)}}\\
&=\frac{n!}{c^\bullet_{n,m}} \frac{\Phi(z,y)^n}{z^{n-1} y^m} \prod_{i=1}^n p_{z,y}(\deg_1(v_i), \deg_2(v_i))\\
&= \frac{n!}{c^\bullet_{n,m}} \frac{\Phi(z,y)^n}{z^{n-1} y^m} \pr{\mathcal{L}_{z,y} = \t}.
\end{align*}
The last expression is a constant factor (independent of $\t$) of $\pr{\mathcal{L}_{z,y} = \t}$, so the proposition follows.
\end{proof}

\subsection{Tilted tree}
\label{subsec:choice-z-y}
We wish to apply results on convergence of multitype Bienaymé trees to our block-decorated tree. For that, we find a tilting of the Bienaymé reproduction law which satisfies the hypotheses of \cite[Theorem~1.6]{ABBST25} when conditioning the tree to have $n$ type-$1$ vertices and $m$ type-$2$ vertices. For the following lemma, we profit from simple equations satisfied by the generating series of (connected, $2$-connected) \serpar classes.

\begin{lemma}
\label{lem:tilting}
For all $\mu \in(1,2)$, there exist $z,y>0$ such that $(1 \quad \mu)$ is a left eigenvector of the mean matrix of $\mathcal{L}_{z,y}$ for the value $1$.
\end{lemma}
\begin{proof}
The mean matrix for the $2$-type law $\mathcal{L}_{z,y}$ reads
\[M_{z,y} = \begin{pmatrix}
    \frac{z \Phi'(z,y)}{\Phi(z,y)} & \frac{y \Phi_y(z,y)}{\Phi(z,y)}\\
    0 & 0\\
\end{pmatrix} =: \begin{pmatrix}
    F(z,y) & G(z,y)\\
    0 & 0\\
\end{pmatrix}.\]
Then $(1 \quad \mu)$ is a left eigenvector of $M_{z,y}$ for the value $1$ when
\[\begin{cases}
F(z,y) = 1\\
G(z,y) = \mu.
\end{cases}\]
\Cref{eq:block-stable} gives that, for the radius $\rho(y)$ of convergence of $C^\bullet(\cdot,y)$, it holds that
\[\rho(y) = \frac{C^\bullet(\rho(y), y)}{\Phi(C^\bullet(\rho(y),y),y)}\qquad\text{and}\qquad \rho(y) B''(C^\bullet(\rho(y), y), y) \Phi(C^\bullet(\rho(y),y),y) = 1,\]
so
\begin{equation}
\label{eq:choice-z}
\frac{C^\bullet(\rho(y), y) \Phi'(C^\bullet(\rho(y), y), y)}{\Phi(C^\bullet(\rho(y),y),y)} = F(C^\bullet(\rho(y),y),y) = 1.
\end{equation}
Therefore, we fix
\[z = z(y) = C^\bullet(\rho(y), y).\]

It remains to find a value for $y$ such that
\[g(y) := G(z(y),y) = \frac{y \Phi_y(C^\bullet(\rho(y), y),y)}{\Phi(C^\bullet(\rho(y), y),y)} = \mu.\]
The function $g$ is continuous, so it suffices to show that $g$ takes values on both sides of $\mu$. To that end, we write $g$ in terms of $N$. By definition of $\Phi$ and by \cref{eq:choice-z},
\begin{equation}
\label{eq:in-z-y}
g(y)=y \partialy B'(z(y),y)\quad\text{and}\quad z(y)B''(z(y),y) = 1.
\end{equation}
For the sake of legibility, in what follows, all functions in two arguments are evaluated in $(z(y),y)$ but we do not write this explicitly.

Using \cref{eq:Bxy-N},
\[g(y) = \frac{y z(y) \(2 z(y)^{2} N^{3} +3 z(y) N^{2}-2\)\(1+N\)}{2 \(1+y \) \(z(y)^{2} N^{3} +2 z(y) N^{2}-1\)}.\]
From \cref{eq:Bxx-N,eq:in-z-y}, it holds that
\[N^{6} z(y)^{4} + N^{5} z(y)^{3}+2 N^{3} z(y)^{2}+ 4 N^{2} z(y) - 2 = 0.\]
To decrease the degree in $z(y)$ of this equation, set
\[s = s(y) := z(y) N = z(y) N(z(y),y).\]
Then it holds that
\[s^{6}+s^{5}+2 s^{3} z(y)+4 s^{2} z(y)-2 z(y)^{2} = 0.\]
One has $s\geq 0$ and $z(y) \geq 0$, so it holds that
\begin{equation}
\label{eq:z-s}
z(y) = \(\frac{s}{2}+1+\frac{\sqrt{3 s^{2}+6 s+4}}{2}\) s^{2}.
\end{equation}
Combining \cref{eq:eq-N,eq:z-s} gives
\begin{equation}
\label{eq:y-s}
1+y =\frac{\(s^{3}+s^{2}+\sqrt{3 s^{2}+6 s +4}-s -2\)}{s^{2} \(s +1\)}\exp\({-\frac{2}{\(s +2+\sqrt{3 s^{2}+6 s +4}\) \(s +1\)}}\).
\end{equation}
Therefore, as $s\to\infty$, we have $y\to 0$; and as $s\to0$, we have $y\to \infty$. Since
\[g(y) = \frac{y \(2 s^{3}+3 s^{2}-2 z \! \(y \)\) \(z \! \(y \)+s \)}{2 \(s^{3}+2 s^{2}-z \! \(y \)\) \(1+y \)},\]
using \cref{eq:z-s,eq:y-s}, one gets
\[\lim_{y\to0}g(y)= \lim_{s\to\infty}g(y) = 1\quad\text{and}\quad\lim_{y\to\infty}g(y)= \lim_{s\to0}g(y) = 2,\]
as desired.
\end{proof}

From now on, we fix $\mu\in(1,2)$ and we choose a pair
$(z_\mu,y_\mu)$ satisfying \cref{lem:tilting} and set $x_\mu = \rho(y_\mu)$. Let
\[p_\mu := p_{z_\mu,y_\mu},\qquad \mathcal{L}_\mu := \mathcal{L}_{z_\mu,y_\mu}\]
and $(Z_\mu,Y_\mu)$ have distribution $p_\mu$. In particular, $\E{Z_\mu}=1$.

\begin{lemma}
It holds that
\begin{equation}
\label{def:sigma-mu}
\sigma_\mu^2 := \V{Z_\mu} = 1+z_\mu^2B'''(z_\mu,y_\mu).
\end{equation}
\end{lemma}
\begin{proof}
The probability generating function of $Z_\mu$ is
\[\E{t^{Z_\mu}}=\frac{\Phi(tz_\mu,y_\mu)}{\Phi(z_\mu,y_\mu)}.\]
Since $\Phi(z,y)=\exp(B'(z,y))$ and $z_\mu B''(z_\mu,y_\mu)=1$, we obtain
\[\sigma_\mu^2 =\E{Z_\mu(Z_\mu-1)} =z_\mu^2 \frac{\Phi''(z_\mu,y_\mu)}{\Phi(z_\mu,y_\mu)} =1+z_\mu^2B'''(z_\mu,y_\mu).\]
\end{proof}

One can now check that $(Z_\mu,Y_\mu)$ satisfies the following hypotheses of \cite[Theorem~1.6]{ABBST25}.

\begin{lemma}
\label{lem:exp-moments}
There exist constants $c,C>0$ such that, for all $k\geq0$,
\[ \pr{Z_\mu\geq k}\leq Ce^{-ck} \quad\text{and}\quad \pr{{Y_\mu}\geq k}\leq Ce^{-ck}.\]
\end{lemma}

\begin{lemma}
The mean matrix of $(Z_\mu,{Y_\mu})$ has spectral radius $1$ and is in the reducible setting of \cite[\S1.4]{ABBST25}.
\end{lemma}

Let $\nu_{\T_n}$ be the uniform probability measure on all vertices of $\T_n$, and let $\nu_{\T_n}^{(1)}$ be the uniform probability measure on $V_1(\T_n)$. The preceding exponential-moment and mean-matrix lemmas, together with \cite[Theorem~1.6]{ABBST25}, imply that
\[\(\T_n,r_n,\frac{\sigma_\mu}{2\sqrt n}d_{\T_n},\nu_{\T_n}\)\xrightarrow[n\to\infty]{(d),\,\GHP}\CRT.\]
For our purposes, we need the same convergence with $\nu_{\T_n}^{(1)}$ in place of $\nu_{\T_n}$. We obtain it by passing to the \emph{reduced tree}.

\begin{theorem}
\label{thm:Bienayme-convergence}
Let $\mu\in(1,2)$, and let $m_n=\mu n+O(\sqrt{n})$ be an integer sequence. Let $\T_n = T_{\C^\bullet_{n,m_n}}$. Let $r_n$ be the root of $\T_n$, $d_{\T_n}$ be the graph distance in $\T_n$ and $\mu^{(1)}_{\T_n}$ be the uniform measure on its type-$1$ vertices. Then, for $\sigma_\mu$ defined in \cref{def:sigma-mu}, it holds that
\[\(\T_n, r_n, \frac{\sigma_\mu}{2\sqrt{n}} d_{\T_n}, \mu^{(1)}_{\T_n}\) \xrightarrow[n\to\infty]{(d),\ \GHP} \CRT.\]
Moreover, there exist constants $C,c>0$ such that the height $H(\T_n)$ of $\T_n$ satisfies
\begin{equation}
\label{eq:height-tn}
\pr{H(\T_n) > x} \leq C \exp(-cx^2/n) + C \exp(-cx).
\end{equation}
\end{theorem}
\begin{proof}
Let $\T_n^{\mathrm{red}}$ denote the reduced tree of $\T_n$, obtained by deleting all type-$2$ vertices. Since type-$2$ vertices are infertile, they are all leaves, and hence $\T_n^{\mathrm{red}}$ is precisely the subtree induced by the type-$1$ vertices of $\T_n$. Let $\nu_{\T_n^{\mathrm{red}}}$ denote the uniform measure on the vertices of $\T_n^{\mathrm{red}}$. The proof of \cite[Theorem~1.6]{ABBST25} establishes the GHP convergence of the reduced tree:
\[\(\T_n^{\mathrm{red}}, r_n, \frac{\sigma_\mu}{2\sqrt{n}}d_{\T_n^{\mathrm{red}}}, \nu_{\T_n^{\mathrm{red}}}\)\xrightarrow[n\to\infty]{(d),\,\GHP}\CRT.\]

We then deduce the corresponding convergence for $\T_n$ equipped with the uniform measure on its type-$1$ vertices. Indeed, every vertex of $\T_n$ that is not in $\T_n^{\mathrm{red}}$ is a type-$2$ leaf and thus lies at distance exactly one from $\T_n^{\mathrm{red}}$. Moreover, the uniform measure on the type-$1$ vertices of $\T_n$ coincides with the uniform measure on $\T_n^{\mathrm{red}}$.

Consequently, the rooted GHP distance between these two rescaled measured metric spaces is bounded by $\sigma_\mu/(2\sqrt{n})$, which tends to zero. Thus, the GHP convergence of the reduced tree also implies the corresponding convergence of $\T_n$ equipped with the uniform measure on its type-$1$ vertices.
\end{proof}

\section{Block sizes and maximum degree}
\label{sec:block-sizes}
In this section, we give bounds on block sizes and maximum degrees of the random connected vertex-rooted \serpar graph $\C^\bullet_{n,{m_n}}$.

\subsection{Probabilities}

An important consequence of the choice of $z$ and $y$ in \cref{subsec:choice-z-y} is the following.
\begin{lemma}
\label{lem:prob-conditioning}
For $(Z_{\mu,i},Y_{\mu,i})_{1\leq i\leq n}$ independent copies of $(Z_\mu,{Y_\mu})$, it holds that
\[\pr{\sum_{i=1}^n (Z_{\mu,i},Y_{\mu,i})=(n-1,m_n)} = \Theta(n^{-1}).\]
\end{lemma}
\begin{proof}
By \cref{lem:exp-moments}, $(Z_\mu,{Y_\mu})$ has a covariance matrix, which we call $\Sigma_\mu$. The current lemma is a consequence of a strengthened version \cite[Proposition 4]{Stu22b} of Gnedenko's Local Limit Theorem \cite{Gne48}, which states that
\[\lim_{n\to\infty}\sup_{\mathbf{s}\in\Z^2} A_n(\mathbf{s}) \left| n \pr{\sum_{i=1}^n \(Z_{\mu,i}, Y_{\mu,i}\) = \mathbf{s}} - \varphi_{\mathcal{N}(0,\Sigma_\mu)}\(\frac{\mathbf{s} - n\E{Z_{\mu,i}, Y_{\mu,i}}}{\sqrt{n}}\) \right| = 0,\]
where
\[A_n(\mathbf{s}) = \max\(1, \frac{1}{n}\|\mathbf{s}-n\E{Z_{\mu,i}, Y_{\mu,i}}\|^2_2\),\]
and $\varphi_{\mathcal{N}(0,\Sigma_\mu)}$ is the density of the normal distribution $\mathcal{N}(0,\Sigma_\mu)$.

When $\mathbf{s}=(n-1,m_n)$, since $m_n - \mu n = O\(\sqrt{n}\)$, it holds that
\[A_n(\mathbf{s}) = \max\(1, \frac{1}{n}\|(-1,m_n-\mu n)\|^2_2\)= O(1)\]
and
\[\lim_{n\to\infty} A_n\( (n-1, m_n) \) \left| n\pr{\sum_{i=1}^n \(Z_{\mu,i}, Y_{\mu,i}\) = (n-1,m_n)} - \varphi_{\mathcal{N}(0,\Sigma_\mu)}\(\frac{(-1,m_n - \mu n)}{\sqrt{n}}\) \right| = 0.\]
Thus, using the continuity of $\varphi_{\mathcal{N}(0,\Sigma_\mu)}$, we obtain
\[\pr{\sum_{i=1}^n \(Z_{\mu,i}, Y_{\mu,i}\) = (n-1,m_n)} = \frac{1}{n} \varphi_{\mathcal{N}(0,\Sigma_\mu)}\(0,\frac{m_n - \mu n}{\sqrt{n}}\) + o\(\frac{1}{n}\).\]
\end{proof}

The next result is essential: it shows that the conditioning is not degenerate (if the probability of having an object with $n$ vertices and $m_n$ edges was exponentially small, a lot of the subsequent computations would not work).

\begin{lemma}
\label{lem:boltzmann-growth}
Let $\Gamma C^{\bullet}(x_{\mu},y_{\mu})$ be the output of the Boltzmann generator \cref{algoCbul}. Then
\[\pr{v(\Gamma C^{\bullet}(x_{\mu},y_{\mu})) = n , e(\Gamma C^{\bullet}(x_{\mu},y_{\mu})) = m_n} = \Theta(n^{-2}).\]
\end{lemma}
\begin{proof}
It holds that
\[\pr{v(\Gamma C^{\bullet}(x_{\mu},y_{\mu})) = n , e(\Gamma C^{\bullet}(x_{\mu},y_{\mu})) = m} = \sum_{\t \in \mathcal{T}_{n,m}} \pr{T_{\Gamma C^{\bullet}(x_{\mu},y_{\mu})} = \t}.\]
The explicit writing of \cref{algoCbul} shows that $T_{\Gamma C^\bullet(z_{\mu},y_{\mu})}$ is distributed according to the Bienaymé law $\mathcal{L}_{z_\mu,y_\mu}$. Hence,
\[ \pr{v(\Gamma C^{\bullet}(x_{\mu},y_{\mu})) = n , e(\Gamma C^{\bullet}(x_{\mu},y_{\mu})) = m} = \pr{ |V_1(\mathcal{L}_{z_\mu,y_\mu})|=n , |V_2(\mathcal{L}_{z_\mu,y_\mu})|=m }. \]
Let $(Z_{\mu,i},Y_{\mu,i})_{i\ge1}$ be independent copies of $({Z_\mu},{Y_\mu})$. By the cycle lemma \cite{cycle_lemma} applied on the type-$1$ vertices,
\[ \pr{ |V_1(\mathcal{L}_{z_\mu,y_\mu})|=n,\, |V_2(\mathcal{L}_{z_\mu,y_\mu})|=m } = \frac{1}{n} \pr{ \sum_{i=1}^{n}(Z_{\mu,i},Y_{\mu,i})=(n-1,m) }. \]
Therefore, for every $m_n=\mu n+O(\sqrt{n})$, by \cref{lem:prob-conditioning},
\[ \pr{ v(\Gamma C^{\bullet}(x_{\mu},y_{\mu})) = n , e(\Gamma C^{\bullet}(x_{\mu},y_{\mu})) = m_n } = \Theta(n^{-2}), \]
as desired.
\end{proof}

\subsection{Block sizes}
Next, using the block-decorated tree, we obtain the number of vertices and edges of the largest blocks in $\C^\bullet_{n,{m_n}}$. Recall \cref{eq:def-LV-LE}.

\begin{theorem}[Size of the largest blocks]
\label{th:size-blocks}
Let $\mu\in(1,2)$ and let $m_n=\mu n+O(\sqrt{n})$ be an integer sequence. It holds that
\[L_V(\C^\bullet_{n,{m_n}})=O_{\mathbb P}(\log(n))\qquad\text{and}\qquad L_E(\C^\bullet_{n,{m_n}})=O_{\mathbb P}(\log(n)).\]
\end{theorem}
\begin{proof}
Recall that ${Z_\mu}$ denotes the number of type-$1$ children of a type-$1$ vertex in the block-decorated tree $\T_n$ corresponding to $\C^\bullet_{n,m_n}$. By \cref{eq:asympt-coeff-Phi}, as $j\to\infty$ it holds that
\[\pr{{Z_\mu}=j} \sim \frac{c}{\Phi(z_\mu,y_\mu)} j^{-3/2} \(\frac{z_\mu}{R(y_\mu)}\)^j,\quad\text{so}\quad \pr{{Z_\mu}>j} \sim c'j^{-3/2} \(\frac{z_\mu}{R(y_\mu)}\)^j\]
for some constant $c'>0$.

Let $\T_n = T_{\C^\bullet_{n,m_n}}$ Let $f:\N\to\R_+$ be a positive function. Using \cref{lem:prob-conditioning} and a union bound, it holds that
\begin{align*}
&\pr{\text{a block of $\C^\bullet_{n,m_n}$ has more than $f(n)$ vertices}}\\
&\leq \pr{\text{a set of blocks decorating $\T_n$ has more than $f(n)$ vertices}}\\
&= \pr{\exists\,1\leq i\leq n:\,Z_{\mu,i}\geq f(n) \left| \sum_{i=1}^n (Z_{\mu,i},Y_{\mu,i})=(n-1,m_n)\right . }\\
&\leq \frac{\pr{\exists\,1\leq i\leq n:\,Z_{\mu,i}\geq f(n)}}
{\pr{\sum_{i=1}^n (Z_{\mu,i},Y_{\mu,i})=(n-1,m_n)}} =O\( n^2 f(n)^{-3/2}\(\frac{z_\mu}{R(y_\mu)}\)^{f(n)}\).
\end{align*}
Since $z_\mu<R(y_\mu)$ by choice, we choose $C>0$ sufficiently large and set $f(n)=C\log(n)$ so that
\[n^2 f(n)^{-3/2} \(\frac{z}{R(y)}\)^{f(n)}= O\(\frac{n^{2+C\log(z/R(y))}}{(\log(n))^{3/2}}\)\xrightarrow[n\to\infty]{}0.\]

Thus, with high probability, no type-$1$ vertex of the conditioned block-decorated tree has more than $C\log(n)$ type-$1$ children. Consequently, the number of vertices contained in the largest set of blocks decorating a type-$1$ vertex is $O(\log(n))$ with high probability. Since every \serpar block has at most twice as many edges as vertices, the corresponding number of edges is also $O(\log(n))$.
\end{proof}

\subsection{Maximum degree}
We deduce the following result about maximum degree in connected \serpar graphs.
\begin{theorem}
\label{th:max-degree}
Let $\mu\in(1,2)$ and let $m_n=\mu n+O(\sqrt{n})$ be an integer sequence. It holds that
\[\Delta(\C^\bullet_{n,{m_n}}) = O_{\mathbb{P}}\(\log(n)\).\]
\end{theorem}
\begin{proof}
Let $v$ be a non-root vertex of a connected rooted \serpar graph $\c$. By construction of the procedure to obtain $\TT_{\c}$, the vertex $v$ is associated to a unique type-$1$ vertex $v_T$ of $\TT_{\c}$. Let $p(v_T)$ be the parent of $v_T$.

The degree of a vertex is bounded by the sum of the number of vertices of all the blocks it belongs to. A block that $v$ belongs to is either in the decoration of $v_T$ or in the decoration of $p(v_T)$ (if it exists). Therefore, the degree of $v$ is bounded by the sum of the number of vertices in the decorations of $v_T$ and of $p(v_T)$. The proof of \cref{th:size-blocks} shows that, in $\C^\bullet_{n,{m_n}}$, these decorations have $O(\log(n))$ vertices with high probability.
\end{proof}

\section{Local weak limit}
\label{sec:local-limit}

\subsection{Size-biased laws}
\label{subsec:size_biasing}

We describe a size-biased version of $\mathcal{L}_\mu$ and distributions on (possibly) infinite graphs derived from it. Define the size-biased law $(\hat{Z}_\mu, \hat{Y}_\mu)$ by
\begin{equation*}
\pr{\left(\hat{Z}_\mu, \hat{Y}_\mu\right) = (n,m)} = n \pr{\left({Z_\mu},{Y_\mu}\right)=(n,m)}.
\end{equation*}

Let $\hat{\mathcal{T}}_\mu^{(\ell)}$ be a distribution on rooted $2$-type trees with a marked vertex at height $\ell$. A type-$1$ vertex is called \emph{mutant} if it samples its number of type-$1$ vertices according to $\hat{Z}_\mu$ and its number of type-$2$ vertices according to $\hat{Y}_\mu$. Otherwise, a type-$1$ vertex is called \emph{normal} and it samples its number of type-$1$ vertices according to $Z_\mu$ and its number of type-$2$ vertices according to $Y_\mu$. A tree sampled from $\hat{\mathcal{T}}_\mu^{(\ell)}$ is obtained as follows.

For $\ell=0$, let $\hat{\mathcal{T}}_\mu^{(0)}$ be an independent copy of the ordinary $2$-type Bienaymé tree with offspring law $\mathcal{L}_\mu$, with its root marked. For $\ell\geq 1$, construct $\hat{\mathcal{T}}_\mu^{(\ell)}$ as follows:
\begin{itemize}
    \item The root is mutant.
    \item Every mutant vertex samples its numbers of type-$1$ and type-$2$ children according to $(\hat Z_\mu,\hat Y_\mu)$.
    \item At each mutant vertex at height strictly smaller than $\ell-1$, one of its type-$1$ children is chosen uniformly at random to be mutant. All other children are normal.
    \item At the mutant vertex at height $\ell-1$, one of its type-$1$ children is chosen uniformly at random and declared to be the marked vertex. All other children are normal.
    \item Every normal type-$1$ vertex reproduces according to $(Z_\mu,Y_\mu)$, producing normal children; type-$2$ vertices are infertile.
\end{itemize}
Thus, the marked vertex has height $\ell$, and the vertices on the path from the root to the parent of the marked vertex are precisely the mutant vertices.

Extend this notion to $\ell=\infty$ by allowing the spine to be infinite (without a ``final'' marked vertex), and denote by $\hat{\mathcal{T}}_\mu^{(\infty)}$ the corresponding distribution on infinite trees.

\subsection{Size-biased decorations}
For $\varphi\in\Phi$, define
\[v(\varphi):=\sum_{\b'\in\varphi}(v(\b')-1)\qquad\text{and}\qquad
e(\varphi):=\sum_{\b'\in\varphi}e(\b').\]
Notice that the root-vertex of each $\b'$ does not count in $v(\varphi)$. In particular, when $\varphi$ decorates a vertex of a block-decorated tree, $v(\varphi)$ is the number of distinct non-root vertices introduced by the blocks in $\varphi$. 

Define the size-biased law on decorations $\widehat{\Phi}_\mu$ by
\begin{equation}
\label{eq:size-biased-decoration}
\pr{\widehat{\Phi}_\mu=\varphi} :=v(\varphi)\,\pr{\Gamma \Phi(z_\mu,y_\mu)=\varphi}.
\end{equation}
This is a probability law because $\E{v(\Gamma \Phi(z_\mu,y_\mu))}=1$. Moreover, its vertex and edge counts have exactly the size-biased law $(\hat{Z}_\mu,\hat{Y}_\mu)$ from \cref{subsec:size_biasing}.

\begin{lemma}
\label{lem:pointed-decoration}
Let $\widehat{\varphi}$ have distribution $\widehat{\Phi}_\mu$, and choose uniformly at random one of its labelled vertices, denoted by $u$. Let $\b'$ be the unique block in $\widehat{\varphi}$ containing $u$, and let $\b'^\bullet$ denote this block with $u$ distinguished.

Then $\widehat{\varphi}\setminus\{\b'\}$ and $\b'^\bullet$ are independent, with respective distributions
\[\Gamma\Phi(z_\mu,y_\mu)\qquad\text{and}\qquad\Gamma B'^\bullet(z_\mu,y_\mu).\]
\end{lemma}

\begin{proof}
By \cref{eq:size-biased-decoration}, for every $\varphi\in\Phi$ and every labelled vertex $u$ of $\varphi$, we have
\[\pr{\widehat{\varphi}=\varphi,\,u\text{ is selected}}=v(\varphi)\pr{\Gamma\Phi(z_\mu,y_\mu)=\varphi}\frac{1}{v(\varphi)}=\pr{\Gamma\Phi(z_\mu,y_\mu)=\varphi}.\]

Recall that $\Phi=\Set\circ\mathcal{B}'$. The Boltzmann construction of $\Phi$ consists of an independent Poisson collection of Boltzmann-distributed blocks. Pointing a uniformly selected non-root vertex therefore selects one block according to its size-biased pointed distribution, independently of the remaining blocks, which retain their original Boltzmann distribution. This concludes the proof.
\end{proof}

Moreover, exchanging the unlabelled root vertex and the distinguished labelled vertex of a pointed derived block, with consistent relabelling of its vertices, preserves its Boltzmann distribution. In particular, $\mathbf{B}'^{\bullet}_\mu\sim
\Gamma B'^\bullet(z_\mu,y_\mu)$, then
\[(\mathbf B'^{\bullet}_\mu)^\leftrightarrow \overset{(d)}= \mathbf B'^{\bullet}_\mu,\]
where $\leftrightarrow$ denotes this exchange.

\subsection{Convergence of the block-decorated tree}
\label{subsec:tree-convergence}
To establish the local convergence of the block-decorated tree $\T_n$ with its original root, we use a rerooting argument. Conditionally on the underlying unrooted labelled graph, the root of $\C^\bullet_{n,m_n}$ is uniformly distributed among its vertices. We may therefore replace it by an independent uniformly chosen vertex without changing the distribution of the rooted graph. This allows us to apply \cite[Theorem~1]{Stu22b}, which provides local convergence when a tree is viewed from a uniformly chosen type-$1$ vertex. However, rerooting the graph does not simply correspond to rerooting its block-decorated tree, since the block decorations depend on the choice of root. We use an augmented $3$-type Bienaym\'e tree to retain the complete decoration information.

Since $\Phi$ is countable, one may choose an injective map
\[\theta:\Phi\longrightarrow\N\setminus\{0\}.\]
For every $\c\in\mathcal{C}^\bullet$, we define the \emph{augmented tree} $\TTa_\c$ from its block-decorated tree $\TT_\c$ as follows. For every type-$1$ vertex $v$ of $T_\c$, with decoration $\varphi_v^{(\c)}\in\Phi$, we attach $\theta(\varphi_v^{(\c)})$ additional type-$3$ children to $v$. These children do not have additional children and are appended after the original type-$1$ and type-$2$ children, whose ordering remains unchanged. We do not retain the decorations as additional marks: they are encoded by the numbers of type-$3$ children. More precisely, for all $v\in V(\c)$,
\[\varphi_v^{(\c)}=\theta^{-1}(\deg_3(\pi(v))),\]
where $\pi : \c \to T_\c$ is the canonical bijection between vertices of $\c$ and type-$1$ vertices of $T_\c$, and $\deg_3(\pi(v))$ denotes the number of type-$3$ children of $\pi(v)$.

Consider the $3$-type Bienaym\'e tree law $\mathcal{L}^\dagger_\mu$ in which
\begin{itemize}
  \item The root has type $1$;
  \item Every type-$1$ vertex independently samples a decoration $\varphi\sim\Gamma\Phi(z_\mu,y_\mu)$ and has $v(\varphi)$ type-$1$ children, $e(\varphi)$ type-$2$ children, and $\theta(\varphi)$ type-$3$ children;
  \item Type-$2$ and type-$3$ vertices are infertile.
\end{itemize}
Then, the tree $\T^\dagger_n = \TTa_{\C^\bullet_{n,m_n}}$ is distributed as a sample from $\mathcal{L}^\dagger_\mu$ conditioned on having $n$ type-$1$ vertices and $m_n$ type-$2$ vertices. Thus, the augmented tree retains exactly the information of the original block-decorated tree, while allowing us to work within the framework of \emph{undecorated} multitype Bienaym\'e trees.

We now apply \cite[Theorem~1]{Stu22b} to establish the local weak limit of $\T^\dagger_n$ and start by defining its limit. Let $\hat{\mathcal{T}}^\dagger_\mu$ denote the $3$-type infinite-spine tree corresponding to $\mathcal{L}^\dagger_\mu$, constructed as follows:
\begin{itemize}
  \item The root $r$ is of type $1$ and belongs to an infinite spine;
  \item Independently at every spine vertex, sample a decoration $\varphi$ according to $\widehat{\Phi}_\mu$, giving rise to $v(\varphi)$ type-$1$ children, $e(\varphi)$ type-$2$ children, and $\theta(\varphi)$ type-$3$ children;
  \item For each spine vertex, one of its type-$1$ children is chosen uniformly at random to continue the spine, while all other type-$1$ children are roots of independent copies of an ordinary $3$-type Bienaym\'e tree sampled according to $\mathcal{L}^\dagger_\mu$;
  \item Types $2$ and $3$ are infertile.
\end{itemize}
In particular, deleting all type-$3$ vertices from $\hat{\mathcal{T}}^\dagger_\mu$ yields $\hat{\mathcal{T}}_\mu^{(\infty)}$. We also define the backwards growing spine version $\hat{\mathcal{T}}^{\dagger,\leftarrow}_\mu$ of $\hat{\mathcal{T}}^{\dagger}_\mu$, constructed as follows:
\begin{itemize}
  \item Start with an infinite spine $u_0 u_1 \dots$ of type-$1$ vertices;
  \item The root $r=u_0$ is the root of an independent copy of $\mathcal{L}^\dagger_\mu$;
  \item For every $i\geq1$, independently sample a decoration $\varphi_i$ according to $\widehat{\Phi}_\mu$ and give a new type-$1$ vertex $u_i$ $v(\varphi_i)$ type-$1$ children, $e(\varphi_i)$ type-$2$ children, and $\theta(\varphi_i)$ type-$3$ children;
  \item For every $i\geq1$, one of the type-$1$ children of $u_i$ is chosen uniformly at random and identified with $u_{i-1}$, while all other type-$1$ children are roots of independent copies of $\mathcal{L}^\dagger_\mu$.
  \item Types $2$ and $3$ are infertile.
\end{itemize}
Thus, $u_1,u_2,\ldots$ form an infinite ancestral spine growing backwards from the marked vertex $r$.

The following is a consequence of \cite[Theorem~1]{Stu22b}.

\begin{lemma}
\label{lem:typical-vertex-convergence}
Let $\mu\in(1,2)$, and let $m_n=\mu n+O(\sqrt{n})$ be an integer sequence. Let  $\T^\dagger_n = \TTa_{\C^\bullet_{n,m_n}}$, and let $u_n$ be a uniformly chosen type-$1$ vertex of this tree. Then
\[(\T^\dagger_n,u_n)\xrightarrow[n\to\infty]{(d)}(\hat{\mathcal{T}}^{\dagger,\leftarrow}_\mu,r)\]
in the extended-fringe topology on marked plane $3$-type trees.
\end{lemma}

\begin{proof}
It suffices to verify the hypotheses of \cite[Theorem~1]{Stu22b}. 

The type-$1$ skeleton is an ordinary critical Bienaymé tree with offspring distribution $Z_\mu$. Since $\E{Z_\mu}=1$ and $\pr{Z_\mu=0}>0$, it is non-degenerate and finite almost surely. As types $2$ and $3$ are infertile and every type-$1$ vertex has finitely many children, the augmented tree is also finite almost surely. Furthermore, each of the three types occurs with positive probability since $\E{Y_\mu}=\mu>0$ and $\theta(\varphi)\geq1$. Moreover, a tree rooted at a type-$1$ vertex in which all non-root type-$1$ vertices are infertile has $1+Z_\mu$ type-$1$ vertices and $\E{1+Z_\mu}=2$.

Finally, by the cycle lemma \cite{cycle_lemma} applied on the type-$1$ vertices,
\[\pr{|V_1(\mathcal{L}^\dagger_\mu)| = n, |V_2(\mathcal{L}^\dagger_\mu)| = m_n}=\frac{1}{n} \pr{\sum_{i=1}^n(Z_{\mu,i},Y_{\mu,i})=(n-1,m_n)}.\]
By \cref{lem:prob-conditioning}, this probability is $\Theta(n^{-2})$. Since the number of type-$1$ vertices is exactly $n$ under the conditioning, one can choose $s_n=n$ and all the hypotheses of \cite[Theorem~1]{Stu22b} are satisfied.
\end{proof}

For $\t^\dagger$ a finite augmented tree and $u\in V_1(\t^\dagger)$, let the rerooted augmented tree $\mathfrak{R}(t^\dagger,u)$ be the augmented tree obtained by decoding the decorations of $\t^\dagger$, reconstructing the underlying graph, rerooting it at the vertex corresponding to $u$, and constructing its augmented tree again.

\begin{lemma}
\label{lem:augmented-rerooting}
Let $\mu\in(1,2)$, and let $m_n=\mu n+O(\sqrt{n})$ be an integer sequence. Let  $\T^\dagger_n = \TTa_{\C^\bullet_{n,m_n}}$, and let $u_n$ be a uniformly chosen type-$1$ vertex of this tree. Then
\[\mathfrak{R}(\T^\dagger_{n},u_n) \overset{(d)}{=} \T^\dagger_n\]
after forgetting the ordering of siblings.
\end{lemma}

\begin{proof}
Conditionally on the underlying labelled graph of $\C^\bullet_{n,m_n}$, its root $r_n$ is uniformly distributed among its vertices. The bijection between graph vertices and type-$1$ vertices of the augmented tree implies that the vertex corresponding to $u_n$ is also uniformly distributed among the graph vertices. Consequently, rerooting the graph at this vertex leaves the distribution of the rooted graph unchanged. This concludes the proof since the augmented tree is determined by the rooted graph.
\end{proof}

For $\hat{\mathcal{T}}^{\dagger,\leftarrow}_\mu$, we extend the definition of $\mathfrak{R}$ by reconstructing the underlying infinite graph and constructing its block-decorated tree rooted at the marked vertex $u$. This is well-defined locally, since every step along the ancestral spine corresponds to traversing at least one block.

\begin{lemma}
\label{lem:rerooted-limit}
The rerooted tree $\mathfrak{R}(\hat{\mathcal{T}}^{\dagger,\leftarrow}_\mu,u)$ has distribution $\hat{\mathcal{T}}^\dagger_\mu$. Moreover, the rerooting map is continuous at $(\hat{\mathcal{T}}^{\dagger,\leftarrow}_\mu,u)$ from the extended-fringe topology to the local topology on rooted unlabelled $3$-type trees, after forgetting the ordering of siblings.
\end{lemma}

\begin{proof}
We first establish continuity. For every fixed radius $k\geq0$, the radius-$k$ neighbourhood of the rerooted graph is determined by finitely many ancestors of the marked vertex and their descendant subtrees. Indeed, each successive ancestor corresponds to traversing at least one block, so ancestors at distance greater than $k$ cannot contribute to this neighbourhood. Since the type-$3$ children retain the complete decoration information, the rerooted neighbourhood is determined by a finite extended fringe subtree of the marked tree. This proves continuity.

We now identify the limiting distribution. Write $u_0=u,u_1,u_2,\ldots$ for the successive vertices along the ancestral spine. Let $\varphi_0$ denote the ordinary decoration at $u_0$, and, for $i\geq1$, let $\varphi_i$ be the size-biased decoration at $u_i$. Let $\b'_i$ be the unique block in $\varphi_i$ containing $u_{i-1}$, and write
\[\psi_i:=\varphi_i\setminus\{\b'_i\}.\]
By \cref{lem:pointed-decoration}, for every $i\geq1$, $\psi_i$ and $\b'^\bullet_i$ are independent, with respective distributions
\[\Gamma\Phi(z_\mu,y_\mu)\qquad\text{and}\qquad\Gamma B'^\bullet(z_\mu,y_\mu).\]
These pairs are also independent for different values of $i$.

When rerooting the graph at $u_0$, the orientation of the path along the ancestral spine is reversed. Recall that $\b'_i$ belongs to the decoration of $u_i$ and contains $u_{i-1}$ as a labelled vertex, while its unlabelled root vertex represents $u_i$. After rerooting, the block is instead attached to $u_{i-1}$, so its unlabelled root vertex becomes $u_{i-1}$ and $u_i$ becomes a labelled vertex. Thus, the block $\b'_i$ is transferred from the decoration of $u_i$ to that of $u_{i-1}$, with its two distinguished vertices exchanged. Consequently, after rerooting, the new decorations are
\[\varphi_0^{\mathrm{new}} =\varphi_0\cup\{(\b'_1)^\leftrightarrow\},\]
and, for $i\geq1$,
\[\varphi_i^{\mathrm{new}}=\psi_i\cup\{(\b'_{i+1})^\leftrightarrow\}.\]
By \cref{lem:pointed-decoration} and the symmetry of pointed blocks under exchange of their distinguished vertices, each of these decorations has law $\widehat{\Phi}_\mu$. Moreover, the decorations are independent along the new spine. The vertex $u_{i+1}$ is precisely the distinguished vertex in $(\b'_{i+1})^\leftrightarrow$ and is therefore, conditionally on the new decoration at $u_i$, uniformly distributed among its type-$1$ children.

Finally, all type-$1$ subtrees branching off this spine retain their original distribution $\mathcal{L}^\dagger_\mu$, independently. Thus, the rerooted tree has precisely the distribution of $\hat{\mathcal{T}}^\dagger_\mu$.
\end{proof}

We can now establish the convergence of the block-decorated tree.

\begin{lemma}
\label{lem:block-tree-convergence}
Let $\mu\in(1,2)$, and let $m_n=\mu n+O(\sqrt{n})$ be an integer sequence. Let $\T_n=T_{\C^\bullet_{n,m_n}}$ and write $r_n$ for its root. Then
\[(\T_n,r_n)\xrightarrow[n\to\infty]{(d)}(\hat{\mathcal{T}}_\mu^{(\infty)},\rho_\infty)\]
in the local topology on rooted unlabelled $2$-type trees.
\end{lemma}

\begin{proof}
By \cref{lem:typical-vertex-convergence} and \cref{lem:rerooted-limit}, it holds that
\[\mathfrak{R}(\T^\dagger_n,u_n) \xrightarrow[n\to\infty]{(d)} \hat{\mathcal{T}}^\dagger_\mu\]
in the local topology on rooted unlabelled $3$-type trees. Moreover, \cref{lem:augmented-rerooting} gives $\mathfrak{R}(\T^\dagger_n,u_n) \overset{(d)}{=}\T^\dagger_n$ so
\[\T^\dagger_n \xrightarrow[n\to\infty]{(d)} \widehat{\mathcal{T}}^\dagger_\mu\]
in the local topology on rooted unlabelled $3$-type trees.

Deleting the type-$3$ vertices is a continuous operation in the local topology. The resulting $2$-type tree has size-biased offspring distribution $(\hat Z_\mu,\hat Y_\mu)$ along its infinite spine, and ordinary offspring distribution $(Z_\mu,Y_\mu)$ away from the spine. It therefore has precisely the distribution $\hat{\mathcal{T}}_\mu^{(\infty)}$ defined in \cref{subsec:size_biasing}.
\end{proof}

\subsection{Local weak limit of the graphs}
\label{subsec:def-C-mu-infty}
Analogously to \cite[\S6.2.2]{Stufler18}, we define the rooted graph $\hat{\mathcal{C}}_\mu^{(\infty)}$, with root $r_\infty$, as the result of the following procedure similar to that for $\hat{\mathcal{T}}_\mu^{(\infty)}$. One starts by sampling a \emph{decorated} $2$-type tree: mutant vertices sample a decoration $\varphi$ with law $\widehat{\Phi}_\mu$ and get $v(\varphi)$ type-$1$ children and $e(\varphi)$ type-$2$ children. Normal vertices sample a decoration $\varphi$ with law $\Gamma\Phi(z_\mu,y_\mu)$ and get $v(\varphi)$ type-$1$ children and $e(\varphi)$ type-$2$ children. Then, the sampling happens as follows:
\begin{itemize}
  \item The root, of type $1$, is mutant;
  \item For each mutant vertex, one of its type-$1$ children is chosen uniformly at random to be mutant, all its other children are normal.
\end{itemize}
Finally, reconstruct a graph from the decorated tree by the same block-gluing procedure used for finite block-decorated trees.

Since every decoration is finite almost surely, each graph vertex has finite degree. Hence, $\hat{\mathcal{C}}_\mu^{(\infty)}$ is almost surely locally finite.

By \cref{lem:block-tree-convergence}, the decorated block trees converge locally. Moreover, the block-gluing procedure is continuous with respect to the local topology: for every $r\geq0$, the rooted radius-$r$ neighbourhood of the reconstructed graph is determined by the decorations at type-$1$ vertices of tree depth strictly smaller than $r$. Therefore, we obtain the following.

\begin{theorem}
\label{thm:local-limit-main}
Let $\mu\in(1,2)$, and let $m_n=\mu n+O(\sqrt{n})$ be an integer sequence. Letting $r_n$ denote the root of $\C^\bullet_{n,m_n}$, after forgetting vertex labels it holds that
\[(\C^\bullet_{n,m_n},r_n) \xrightarrow[n\to\infty]{(d)} (\hat{\mathcal{C}}_\mu^{(\infty)},r_\infty)\]
in the local topology on rooted unlabelled graphs.
\end{theorem}

\section{Scaling limit}
\label{sec:scaling-limit}

We establish a scaling limit for the connected vertex-rooted \serpar graph $\C^\bullet_{n,m_n}$ by comparing its graph distances with distances in its block-decorated tree. Our approach follows Panagiotou, Stufler, and Weller \cite{3graphCRT}, with the modifications required by the simultaneous conditioning on the numbers of vertices and edges.

\begin{theorem}
\label{thm:scaling-limit-main}
Let $\mu\in(1,2)$, and let $m_n=\mu n+O(\sqrt{n})$ be an integer sequence. Let $r_n$ be the root of $\C^\bullet_{n,m_n}$, $d_n$ its graph distance, and $\nu_n$ the uniform measure on its vertices. Then, for
\[\kappa_\mu:=\frac{\sigma_\mu}{2\eta_\mu},\]
where $\sigma_\mu$ and $\eta_\mu$ are defined in \cref{def:sigma-mu,def:eta-mu}, it holds that
\[\(\C^\bullet_{n,m_n},r_n,\frac{\kappa_\mu}{\sqrt n}d_n,\nu_n\)\xrightarrow[n\to\infty]{(d),\,\GHP}\CRT.\]
\end{theorem}

\subsection{Size-biased tree}
For $\ell\in\N$, define $\hat{\mathcal{C}}_\mu^{(\ell)}$ analogously to $\hat{\mathcal{C}}_\mu^{(\infty)}$ in \cref{subsec:def-C-mu-infty}, but with the mutant spine stopped at height $\ell$: the type-$1$ vertex at height $\ell$ is distinguished and is normal, and it and all its descendants are normal. We regard $\hat{\mathcal{C}}_\mu^{(\ell)}$ as a birooted graph, with the root corresponding to the root of the underlying tree and the second distinguished vertex corresponding to the marked vertex at height $\ell$.

We obtain the following analogue of \cite[Lemma~4.1]{3graphCRT}.

\begin{lemma}
For every rooted connected \serpar graph $(\mathfrak{c},r)$ and every vertex $u\in V(\mathfrak{c})$ whose corresponding type-$1$ vertex in $T_{(\mathfrak{c},r)}$ has height $\ell$, it holds that
\[\pr{\hat{\mathcal{C}}_\mu^{(\ell)}=((\mathfrak{c},r),u)}=\pr{\Gamma C^\bullet(x_\mu,y_\mu)=(\mathfrak{c},r)}.\]
\end{lemma}

\begin{proof}
Let $\T$ be an unconditioned tree with law $\mathcal{L}_\mu$. Its decoration assignment, denoted by $\alpha$, is obtained by sampling independently at each type-$1$ vertex a decoration with law $\Gamma\Phi(z_\mu,y_\mu)$ and giving that vertex the numbers of type-$1$ and type-$2$ children prescribed by the decoration. Thus, conditional on the numbers of children, the decorations are independent and uniform among the elements of $\Phi$ with the corresponding vertex and edge counts. We use $\hat{\alpha}_\mu^{(\ell)}$ for the decoration assignment in the finite-spine construction.

For a fixed $2$-type tree $\t\in\mathcal{T}$ with a marked vertex $v$ at height $\ell$, the size-biasing of the offspring distribution is cancelled by the probability of selecting the next spine child. As in \cite[Lemma~4.1]{3graphCRT}, this gives
\[\pr{\hat{\mathcal{T}}_\mu^{(\ell)}=(\t,v)}=\pr{\T=\t}\]
and
\begin{equation}
\label{eq:un-sizebiasing}
\pr{(\hat{\mathcal{T}}_\mu^{(\ell)},\hat{\alpha}_\mu^{(\ell)})=((\t,v),\beta)}=\pr{(\T,\alpha)=(\t,\beta)}.
\end{equation}

Let $\mathcal{T}_{((\mathfrak{c},r),u)}$ denote the set of marked decorated trees $((T,v),\beta)$ that reconstruct to $((\mathfrak{c},r),u)$. By definition of $\hat{\mathcal{C}}_\mu^{(\ell)}$,
\[\pr{\hat{\mathcal{C}}_\mu^{(\ell)}=((\mathfrak{c},r),u)}=\sum_{((T,v),\beta)\in\mathcal{T}_{((\mathfrak{c},r),u)}}\pr{(\hat{\mathcal{T}}_\mu^{(\ell)},\widehat{\alpha}_\mu^{(\ell)})=((\t,v),\beta)}.\]
Using \cref{eq:un-sizebiasing}, we obtain
\[\pr{\hat{\mathcal{C}}_\mu^{(\ell)}=((\mathfrak{c},r),u)}=\sum_{((T,v),\beta)\in\mathcal{T}_{((\mathfrak{c},r),u)}}\pr{(\T,\alpha)=(\t,\beta)}=\pr{\Gamma C^\bullet(x_\mu,y_\mu)=(\mathfrak{c},r)}.\]
\end{proof}

\subsection{Comparison of distances in the graph and in the tree}

For a rooted connected graph $(\c,r_\c)$, the construction of its block-decorated tree gives a canonical bijection
\[\pi_{\c,r_\c}:V(\c)\longrightarrow V_1(T_{\c,r_\c}),\]
which maps $r_\c$ to the root of the tree and every other graph vertex to the type-$1$ vertex created when that graph vertex is first introduced. For the random graph and tree, we write this bijection as $\pi_n$.

For an unrooted connected graph $\c$ and vertices $u,v\in V(\c)$, let $\bar{d}_\c(u,v)$ be the number of blocks in the unique block sequence joining $u$ to $v$ in the block-cut tree of $\c$, with $\bar{d}_\c(u,u)=0$. Equivalently, this is the number of blocks traversed by a shortest $u$--$v$ path. The construction of the block-decorated tree gives, for any choice of root $r\in V(\c)$,
\begin{equation}
\label{eq:block-tree-distance}
\bar{d}_\c(u,v)\leq d_{T_{\c,r}}\(\pi_{\c,r}(u),\pi_{\c,r}(v)\) \leq\bar{d}_\c(u,v)+1.
\end{equation}
When the tree is rooted at $u$, its path from the root to $v$ has one type-$1$ edge for each block in this block sequence, and hence has length $\bar{d}_\c(u,v)$.

For a pointed derived block $B\in\mathcal{B}'^\bullet$, let $\sp(B):=d_B(*,r)$, where $*$ denotes the unlabelled root vertex and $r$ the distinguished non-root vertex. Let $\mathbf{B}'^\bullet_\mu$ be a random pointed derived block distributed according to the Boltzmann distribution with parameters $(z_\mu,y_\mu)$, that is, $\mathbf{B}'^\bullet_\mu\sim\Gamma\mathcal{B}'^\bullet(z_\mu,y_\mu)$. We define
\begin{equation}
\label{def:eta-mu}
\eta_\mu:=\E{\sp(\mathbf{B}'^\bullet_\mu)}.
\end{equation}
The size-biasing of a decoration by its number of type-$1$ children, followed by the uniform choice of one such child, selects a block with one distinguished non-root vertex. The selected pointed block therefore has law $\Gamma\mathcal{B}'^\bullet(z_\mu,y_\mu)$.

Throughout this subsection, let $\T_n:=T_{\C^\bullet_{n,m_n}}$. To prove GHP convergence, it is enough to show that for all $s > 1$ and $0 < \varepsilon < 1/2$ with $2 \varepsilon s > 1$, with high probability as $n \rightarrow \infty$ it holds that for all $u,v \in \C^\bullet_{n,m_n}$,
\[ |d_{\C^\bullet_{n,m_n}}(u,v) - \eta_\mu \cdot d_{\T_n}(\pi_n(u),\pi_n(v))| \le d_{\T_n}(\pi_n(u),\pi_n(v))^{1/2+\varepsilon} + O(\log^{s+1} n).\]
However, this is not enough for the height and diameter results of \cref{cor:height-diameter}, which is why we prove stronger results in the following.

Throughout the rest of this subsection, let $\T_n:=T_{\C^\bullet_{n,m_n}}$, and let $r_n$ be its root. Write
\[H_n^{(1)}:=\max_{v\in V_1(\T_n)}d_{\T_n}(r_n,v),\qquad D_n^{(1)}:=\max_{u,v\in V_1(\T_n)}d_{\T_n}(u,v).\]

\begin{lemma}
\label{lem:tree-height-moments}
For every $q>0$, there exists a constant $C_q>0$ such that
\[\E{(H_n^{(1)})^q+(D_n^{(1)})^q}\leq C_q n^{q/2}.\]
\end{lemma}
\begin{proof}
By \cref{eq:height-tn}, for every $q>0$,
\[\E{H(\T_n)^q} =q\int_0^\infty x^{q-1}\pr{H(\T_n)>x}\,dx=O(n^{q/2}).\]
Since $H_n^{(1)}\leq H(\T_n)$ and $D_n^{(1)}\leq2H(\T_n)$, the result follows.
\end{proof}

\begin{proposition}
\label{prop:distance-comp}
Let $\mu\in(1,2)$, and let $m_n=\mu n+O(\sqrt n)$ be an integer sequence. Fix $s>1$ and $\varepsilon\in(0,1/2)$ such that $2\varepsilon s>1$, and define
\[R_n:=\max_{u,v\in V(\C^\bullet_{n,m_n})}\left|d_n(u,v)-\eta_\mu d_{\T_n}\(\pi_n(u),\pi_n(v)\)\right|.\]
For every $A>0$, there exist constants $C_A,c_A>0$ and events $E_n$ such that
\[\pr{E_n^c}\leq C_A n^{-A}\]
and, conditioned on $E_n$,
\[R_n\leq(D_n^{(1)})^{1/2+\varepsilon}+C_A\log^{s+1}(n).\]
\end{proposition}
\begin{proof}
Write
\[\bar{d}_n(u,v):=\bar{d}_{\C^\bullet_{n,m_n}}(u,v).\]
Recall from the proof of \cref{th:size-blocks} that, for sufficiently large $f(n)$,
\[\pr{L_V(\C^\bullet_{n,m_n})>f(n)}\leq Cn^2f(n)^{-3/2}\left(\frac{z_\mu}{R(y_\mu)}\right)^{f(n)}.\]
Since $z_\mu<R(y_\mu)$, for every $A>0$ we may choose $K_A>0$ sufficiently large such that
\[\pr{L_V(\C^\bullet_{n,m_n})>K_A\log(n)}=O(n^{-A}).\]

On the event that all blocks have at most $K_A\log(n)$ vertices, consider first pairs $u,v$ satisfying $\bar{d}_n(u,v)\leq\log^s(n)$. The global distance between $u$ and $v$ is bounded by the size of the blocks along the path from $u$ to $v$ so
\[d_n(u,v)\leq\bar{d}_n(u,v)L_V(\C^\bullet_{n,m_n})=O(\log^{s+1}(n)).\]
Together with \cref{eq:block-tree-distance}, this gives
\[\left|d_n(u,v)-\eta_\mu d_{\T_n}(\pi_n(u),\pi_n(v))\right|=O(\log^{s+1}(n)).\]

Now consider pairs $u,v$ satisfying $\bar{d}_n(u,v)>\log^s(n)$. Using the size-biased tree construction from \cref{subsec:size_biasing}, the successive graph distances along the corresponding spine are independent random variables distributed as $\sp(\mathbf{B}'^\bullet_\mu)$. 

Since $z_\mu<R(y_\mu)$, these random variables have finite exponential moments. By \cite[Lemma~3.10]{3graphCRT}, the moderate deviation inequality for sums of independent random variables, together with the same conditioning and union-bound argument as in the proof of \cite[Lemma~5.4]{3graphCRT}, yields a failure probability bounded by
\[Cn^5\exp\left(-c(\log(n))^{2\varepsilon s}\right).\]
On the complementary event, simultaneously for all such pairs,
\[|d_n(u,v)-\eta_\mu\bar{d}_n(u,v)|\leq\bar{d}_n(u,v)^{1/2+\varepsilon}.\]
Using \cref{eq:block-tree-distance}, we consequently obtain
\[|d_n(u,v)-\eta_\mu d_{\T_n}(\pi_n(u),\pi_n(v))|\leq d_{\T_n}(\pi_n(u),\pi_n(v))^{1/2+\varepsilon}+\eta_\mu.\]
The constant $\eta_\mu$ can be absorbed into the logarithmic error term.

Combining the two cases, we obtain an event $E_n$ such that
\[\pr{E_n^c}\leq C_A n^{-A}+Cn^5\exp\left(-c(\log(n))^{2\varepsilon s}\right).\]
Since $2\varepsilon s>1$, the second term is smaller than every negative power of $n$. Increasing the constants if necessary, we obtain
\[\pr{E_n^c}\leq C_A n^{-A}.\]
Moreover, on $E_n$,
\[R_n\leq(D_n^{(1)})^{1/2+\varepsilon}+C_A\log^{s+1}(n).\]
This concludes the proof.
\end{proof}

\begin{lemma}
\label{lem:distance-error-moments}
For every $p>0$, we have
\[\E{\left(\frac{R_n}{\sqrt n}\right)^p}\xrightarrow[n\to\infty]{}0.\]
\end{lemma}

\begin{proof}
Fix $p>0$ and choose $A>p/2$. By \cref{prop:distance-comp}, on the event $E_n$,
\[R_n\leq(D_n^{(1)})^{1/2+\varepsilon}+C_A\log^{s+1}(n).\]
Consequently,
\[\E{\left(\frac{R_n}{\sqrt n}\right)^p\mathbf{1}_{E_n}}\leq C_p n^{-p/2}\left(\E{(D_n^{(1)})^{p(1/2+\varepsilon)}}+(\log(n))^{p(s+1)}\right).\]
By \cref{lem:tree-height-moments}, the right-hand side is
\[O\left(n^{-p(1/4-\varepsilon/2)}+n^{-p/2}(\log(n))^{p(s+1)}\right)=o(1),\]
where we used $\varepsilon<1/2$.

On the other hand, deterministically $R_n\leq Cn$, since both the graph and the tree have $O(n)$ vertices. Therefore,
\[\E{\left(\frac{R_n}{\sqrt n}\right)^p\mathbf{1}_{E_n^c}}\leq Cn^{p/2}\pr{E_n^c}.\]
By \cref{prop:distance-comp}, choosing $A>p/2$ in the construction of $E_n$, the right-hand side tends to zero. Combining the two estimates proves the lemma.
\end{proof}

\subsection{Gromov--Hausdorff--Prokhorov convergence}

We now transfer the scaling limit of the block-decorated tree to the original graph.

\begin{proof}[Proof of \cref{thm:scaling-limit-main}]
By \cref{thm:Bienayme-convergence}, we have
\[\(\T_n,r_n,\frac{\sigma_\mu}{2\sqrt n}d_{\T_n},\nu_{\T_n}^{(1)}\)\xrightarrow[n\to\infty]{(d),\,\GHP}\CRT,\]
where $\nu_{\T_n}^{(1)}$ denotes the uniform measure on the type-$1$ vertices of $\T_n$.

Consider the correspondence
\[\mathcal R_n:=\{(u,\pi_n(u)):u\in V(\C^\bullet_{n,m_n})\}.\]
It respects the roots, and the uniform measure on the vertices of $\C^\bullet_{n,m_n}$ is transported by $\pi_n$ to $\nu_{\T_n}^{(1)}$.

Moreover, by \cref{prop:distance-comp}, the distortion of this correspondence, when the graph and tree distances are respectively rescaled by $\kappa_\mu/\sqrt n$ and $\sigma_\mu/(2\sqrt n)$, is bounded by $\kappa_\mu R_n/\sqrt n$, since $\kappa_\mu\eta_\mu=\sigma_\mu/2$.

By \cref{lem:tree-height-moments} and \cref{lem:distance-error-moments}, we have
\[\frac{R_n}{\sqrt n}\xrightarrow[n\to\infty]{(\mathbb{P})}0.\]
The coupling of the two uniform measures is supported on $\mathcal R_n$, so the Prokhorov part of the GHP distance contributes no additional error. Consequently,
\[d_{\GHP}\(\(\C^\bullet_{n,m_n},r_n,\frac{\kappa_\mu}{\sqrt n}d_n,\nu_n\),\(\T_n,r_n,\frac{\sigma_\mu}{2\sqrt n}d_{\T_n},\nu_{\T_n}^{(1)}\)\)\xrightarrow[n\to\infty]{(\mathbb{P})}0.\]
The convergence now follows from \cref{thm:Bienayme-convergence}.
\end{proof}

\section{Height and diameter}
\label{sec:height-diameter}

For the one-parameter model, the corresponding convergence results for random graphs were established by Panagiotou, Stufler, and Weller \cite[Corollary~5.2]{3graphCRT}. In our two-parameter setting, the convergence in distribution follows directly from the GHP scaling limit, whereas convergence of moments requires additional estimates.

In contrast to \cite[Theorem~6.1]{3graphCRT}, we do not establish sub-Gaussian tail bounds for the graph height and diameter. Instead, the height tail bound for the conditioned $2$-type Bienaymé tree, together with the quantitative graph--tree distance comparison, provides sufficient moment bounds to establish uniform integrability.

\begin{theorem}
\label{cor:height-diameter}
Let $\mu\in(1,2)$, and let $m_n=\mu n+O(\sqrt n)$ be an integer sequence. Write
\[H_n:=H(\C^\bullet_{n,m_n}),\qquad D_n:=D(\C^\bullet_{n,m_n}).\]
Then
\[\(\frac{\kappa_\mu}{\sqrt n}H_n,\frac{\kappa_\mu}{\sqrt n}D_n\)\xrightarrow[n\to\infty]{(d)}\(H(\mathcal{T}_\e),D(\mathcal{T}_\e)\).\]
Moreover, for every $p>0$, the corresponding moments converge:
\[\E{\(\frac{\kappa_\mu H_n}{\sqrt n}\)^p}\longrightarrow\E{H(\mathcal{T}_\e)^p}\]
and
\[\E{\(\frac{\kappa_\mu D_n}{\sqrt n}\)^p}\longrightarrow\E{D(\mathcal{T}_\e)^p}.\]
\end{theorem}

\begin{proof}
By \cref{thm:scaling-limit-main}, the rescaled rooted measured metric spaces converge in distribution in the GHP topology to the Brownian CRT. Since height and diameter are continuous functionals with respect to rooted Gromov--Hausdorff convergence, the asserted joint convergence in distribution follows.

It remains to prove convergence of moments. By \cref{lem:tree-height-moments}, for every $q>0$,
\[\E{(H_n^{(1)})^q+(D_n^{(1)})^q}=O(n^{q/2}).\]
Moreover, \cref{lem:distance-error-moments} implies that, for every $q>0$,
\[\E{\(\frac{R_n}{\sqrt n}\)^q}\longrightarrow0.\]

Recall that $\kappa_\mu=\sigma_\mu/(2\eta_\mu)$. By the definition of $R_n$, we have
\[\left|\frac{\kappa_\mu H_n}{\sqrt n}-\frac{\sigma_\mu H_n^{(1)}}{2\sqrt n}\right|\leq\frac{\kappa_\mu R_n}{\sqrt n}\]
and
\[\left|\frac{\kappa_\mu D_n}{\sqrt n}-\frac{\sigma_\mu D_n^{(1)}}{2\sqrt n}\right|\leq\frac{\kappa_\mu R_n}{\sqrt n}.\]
Consequently, for every $q>0$,
\[\sup_n\E{\(\frac{\kappa_\mu H_n}{\sqrt n}\)^q+\(\frac{\kappa_\mu D_n}{\sqrt n}\)^q}<\infty.\]

Fix $p>0$ and choose $q>\max\{p,1\}$. The preceding bounds imply uniform integrability of the $p$-th powers of the rescaled height and diameter. Their convergence in distribution therefore yields convergence of their $p$-th moments.
\end{proof}

\section{Conclusion}

This paper provides a method for studying scaling limits of graph classes conditioned simultaneously on their numbers of vertices and edges. While we have focused on series-parallel graphs, the approach may extend to other subcritical graph classes. Further work could investigate additional structural parameters, including sharper estimates for the maximum degree. In particular, the method to study maximal degree developed in \cite{DKPSS26} should be adaptable to the present labelled setting.

\section*{AI Disclosure}
No generative AI was used for developing ideas or proving any mathematical statement. Generative AI was only used to help with the redaction of several sections of the manuscript, which the authors subsequently proofread and adapted.

\section*{Acknowledgements}
This research was supported in part by the Austrian Science Fund (FWF) [10.55776/F1002]. For open access purposes, the authors have applied a CC BY public copyright license to any author-accepted manuscript version arising from this submission.

\Addresses

\bibliographystyle{alphaurl}
\bibliography{references.bib}

@article{GN09,
	author = {Gim{\'e}nez, Omer and Noy, Marc},
	doi = {10.1090/S0894-0347-08-00624-3},
	journal = {Journal of the American Mathematical Society},
	number = {2},
	pages = {309--329},
	title = {Asymptotic enumeration and limit laws of planar graphs},
	volume = {22},
	year = {2009}}

@article{Pan09,
	author = {Konstantinos Panagiotou},
	doi = {10.46298/dmtcs.2710},
	eid = 46,
	issn = {1365-8050},
	issuetitle = {Proceedings},
	journal = {Discrete Mathematics \& Theoretical Computer Science},
	language = {English},
	month = {Jan},
	title = {Blocks in Constrained Random Graphs with Fixed Average Degree},
	url = {http://dmtcs.episciences.org/2710},
	volume = {DMTCS Proceedings vol. AK, 21st International Conference on Formal Power Series and Algebraic Combinatorics (FPSAC 2009)},
	year = {2009}}

@article{CRTII,
	author = {Aldous, David},
	booktitle = {Stochastic Analysis},
	doi = {10.1017/cbo9780511662980.003},
	journal = {Stochastic analysis},
	month = oct,
	pages = {23--70},
	publisher = {Durham},
	title = {The continuum random tree. {II}. An overview},
	volume = {167},
	year = {1991}}

@article{CRT,
	author = {David Aldous},
	doi = {10.1214/aop/1176989404},
	issn = {0091-1798},
	journal = {The Annals of Probability},
	month = jan,
	number = {1},
	pages = {248 -- 289},
	publisher = {Institute of Mathematical Statistics},
	title = {{The Continuum Random Tree III}},
	volume = {21},
	year = {1993}}

@article{Ald91_CRT1,
	author = {David Aldous},
	doi = {10.1214/aop/1176990534},
	journal = {The Annals of Probability},
	number = {1},
	pages = {1 -- 28},
	publisher = {Institute of Mathematical Statistics},
	title = {{The Continuum Random Tree. I}},
	url = {https://doi.org/10.1214/aop/1176990534},
	volume = {19},
	year = {1991}}

@inproceedings{DN13,
	address = {USA},
	author = {Drmota, Michael and Noy, Marc},
	booktitle = {Proceedings of the Meeting on Analytic Algorithmics and Combinatorics},
	location = {New Orleans, Louisiana},
	numpages = {7},
	pages = {1--7},
	publisher = {Society for Industrial and Applied Mathematics},
	title = {Extremal parameters in sub-critical graph classes},
	year = {2013}}

@book{flajolet_sedgewick_2009,
	author = {Flajolet, Philippe and Sedgewick, Robert},
	doi = {10.1017/CBO9780511801655},
	isbn = {978-0521898065},
	month = jan,
	pages = {I--XIII, 1--810},
	place = {Cambridge},
	publisher = {Cambridge University Press},
	title = {Analytic Combinatorics},
	year = {2009}}

@book{diestel2025graph,
	author = {Diestel, Reinhard},
	doi = {10.1007/978-3-662-70107-2},
	edition = {Fifth},
	publisher = {Springer Nature},
	title = {Graph theory},
	year = {2025}}

@book{harary1969,
	author = {Harary, Frank},
	doi = {10.21236/ad0705364},
	isbn = {9788185015552},
	lccn = {69019989},
	month = nov,
	publisher = {Addison-Wesley Publishing Company},
	series = {Addison-Wesley series in mathematics},
	title = {Graph Theory},
	year = {1969}}

@article{Rob70,
	author = {Robert W. Robinson},
	doi = {https://doi.org/10.1016/S0021-9800(70)80089-8},
	issn = {0021-9800},
	journal = {Journal of Combinatorial Theory},
	number = {4},
	pages = {327-356},
	title = {Enumeration of non-separable graphs},
	volume = {9},
	year = {1970}}

@article{Lab81,
	author = {Gilbert Labelle},
	doi = {10.1016/0001-8708(81)90041-4},
	issn = {0001-8708},
	journal = {Advances in Mathematics},
	number = {3},
	pages = {217-247},
	title = {Une nouvelle d{\'e}monstration combinatoire des formules d'inversion de Lagrange},
	volume = {42},
	year = {1981}}

@article{ABBHK22,
	author = {Louigi Addario-Berry and Anna Brandenberger and Jad Hamdan and C{\'e}line Kerriou},
	doi = {10.1214/22-EJP842},
	journal = {Electronic Journal of Probability},
	number = {none},
	pages = {1 -- 24},
	publisher = {Institute of Mathematical Statistics and Bernoulli Society},
	title = {{Universal height and width bounds for random trees}},
	volume = {27},
	year = {2022}}

@inproceedings{Noy-ICM2014,
	author = {Noy, Marc},
	booktitle = {Proceedings of the {I}nternational {C}ongress of {M}athematicians---{S}eoul 2014. {V}ol. {IV}},
	pages = {407--430},
	publisher = {Kyung Moon Sa, Seoul},
	title = {Random planar graphs and beyond},
	year = {2014}}

@article{KL2012,
	author = {Kang, Mihyun and \L uczak, Tomasz},
	doi = {10.1090/S0002-9947-2012-05502-4},
	fjournal = {Transactions of the American Mathematical Society},
	issn = {0002-9947,1088-6850},
	journal = {Trans. Amer. Math. Soc.},
	mrclass = {05C80 (05C10 05C30)},
	mrnumber = {2912453},
	mrreviewer = {David\ B.\ Penman},
	number = {8},
	pages = {4239--4265},
	title = {Two critical periods in the evolution of random planar graphs},
	url = {https://doi.org/10.1090/S0002-9947-2012-05502-4},
	volume = {364},
	year = {2012}}

@article{MSW2005,
	author = {McDiarmid, Colin and Steger, Angelika and Welsh, Dominic J.	A.},
	fjournal = {Journal of Combinatorial Theory. Series B},
	journal = {J. Combin. Theory Ser. B},
	number = {2},
	pages = {187--205},
	title = {Random planar graphs},
	volume = {93},
	year = {2005}}

@article{ER60,
	author = {Erd{\H{o}}s, Paul and R\'enyi, Alfr\'ed},
	fjournal = {A Magyar Tudom\'anyos Akad\'emia. Matematikai Kutat\'o{} Int\'ezet\'enek K\"ozlem\'enyei},
	journal = {Magyar Tud. Akad. Mat. Kutat\'o{} Int. K\"ozl.},
	pages = {17--61},
	title = {On the evolution of random graphs},
	volume = {5},
	year = {1960}}

@article{ER59,
	author = {Erd{\H{o}}s, Paul and R\'enyi, Alfr\'ed},
	fjournal = {Publicationes Mathematicae Debrecen},
	journal = {Publ. Math. Debrecen},
	pages = {290--297},
	title = {On random graphs. {I}},
	volume = {6},
	year = {1959}}

@article{DKPSS26,
	author = {Michael Drmota and Veronika Kraus and Konstantinos Panagiotou and Z{\'e}phyr Salvy and Benedikt Stufler},
	journal = {In preparation},
	pages = {1--40},
	title = {The maximal degree of random unlabelled series-parallel graphs},
	year = {2026}}

@article{DFKKR11,
	author = {Drmota, Michael and Fusy, \'{E}ric and Kang, Mihyun and Kraus, Veronika and Ru\'{e}, Juanjo},
	doi = {10.1137/100790161},
	issn = {0895-4801},
	journal = {SIAM Journal on Discrete Mathematics},
	month = jan,
	number = {4},
	pages = {1615-1651},
	publisher = {Society for Industrial & Applied Mathematics (SIAM)},
	title = {Asymptotic Study of Subcritical Graph Classes},
	volume = {25},
	year = {2011}}

@article{Stufler18,
	author = {Stufler, Benedikt},
	doi = {10.37236/7328},
	issn = {1077-8926},
	journal = {The Electronic Journal of Combinatorics},
	month = jul,
	number = {3},
	pages = {3},
	publisher = {The Electronic Journal of Combinatorics},
	title = {Random Enriched Trees with Applications to Random Graphs},
	volume = {25},
	year = {2018}}

@article{Stufler-survey-2020,
	author = {Benedikt Stufler},
	doi = {10.1214/19-PS338},
	issn = {1549-5787},
	journal = {Probability Surveys},
	month = jan,
	pages = {318--477},
	publisher = {Institute of Mathematical Statistics and Bernoulli Society},
	title = {{Limits of random tree-like discrete structures}},
	volume = {17},
	year = {2020}}

@article{3graphCRT,
	author = {Konstantinos Panagiotou and Benedikt Stufler and Kerstin Weller},
	doi = {10.1214/15-AOP1048},
	issn = {0091-1798},
	journal = {The Annals of Probability},
	month = sep,
	number = {5},
	pages = {3291 -- 3334},
	publisher = {Institute of Mathematical Statistics},
	title = {{Scaling limits of random graphs from subcritical classes}},
	volume = {44},
	year = {2016}}

@article{cycle_lemma,
	author = {A. Dvoretzky and Th. Motzkin},
	doi = {10.1215/S0012-7094-47-01423-3},
	issn = {0012-7094},
	journal = {Duke Mathematical Journal},
	month = jun,
	number = {2},
	pages = {305 -- 313},
	publisher = {Duke University Press},
	title = {{A problem of arrangements}},
	volume = {14},
	year = {1947}}

@article{DGN11b,
	author = {Drmota, Michael and Gim{\'e}nez, Omer and Noy, Marc},
	doi = {10.1017/S0963548311000198},
	journal = {Combinatorics, Probability and Computing},
	number = {4},
	pages = {529--570},
	title = {The Maximum Degree of Series-Parallel Graphs},
	volume = {20},
	year = {2011}}

@article{boltzmann-substitution,
	author = {Fusy, \'{E}ric},
	doi = {https://doi.org/10.1002/rsa.20275},
	issn = {1042-9832},
	journal = {Random Structures \& Algorithms},
	month = jun,
	number = {4},
	pages = {464-522},
	publisher = {Wiley},
	title = {Uniform random sampling of planar graphs in linear time},
	volume = {35},
	year = {2009}}

@article{boltzmann_gen,
	author = {Duchon, Philippe and Flajolet, Philippe and Louchard, Guy and Schaeffer, Gilles},
	doi = {10.1017/S0963548304006315},
	journal = {Combinatorics Probability and Computing},
	month = feb,
	title = {Boltzmann Samplers For The Random Generation Of Combinatorial Structures},
	volume = {13},
	year = {2003}}

@misc{ABBST25,
	archiveprefix = {arXiv},
	author = {Louigi Addario-Berry and Philipp Beltran and Benedikt Stufler and Paul Th{\'e}venin},
	eprint = {2507.23241},
	primaryclass = {math.PR},
	title = {Scaling limits of multitype {B}ienaym\'e trees},
	year = {2025}}

@article{Stu22b,
	author = {Stufler, Benedikt},
	date = {2022/06/01},
	doi = {10.1007/s10959-020-01069-y},
	id = {Stufler2022},
	isbn = {1572-9230},
	journal = {Journal of Theoretical Probability},
	number = {2},
	pages = {653--684},
	title = {Rerooting Multi-type Branching Trees: The Infinite Spine Case},
	volume = {35},
	year = {2022}}

@article{Gne48,
	author = {B. V. Gnedenko},
	journal = {Uspekhi Mat. Nauk},
	number = {3},
	pages = {187--194},
	title = {On a local limit theorem of the theory of probability},
	volume = {3},
	year = {1948}}

@article{BGKN07,
	author = {Manuel Bodirsky and Omer Gim{\'e}nez and Mihyun Kang and Marc Noy},
	doi = {https://doi.org/10.1016/j.ejc.2007.04.011},
	issn = {0195-6698},
	journal = {European Journal of Combinatorics},
	number = {8},
	pages = {2091-2105},
	title = {Enumeration and limit laws for series--parallel graphs},
	volume = {28},
	year = {2007}}

@article{Tut1962,
	author = {Tutte, William Thomas},
	doi = {https://doi.org/10.4153/CJM-1962-002-9},
	journal = {Canadian Journal of Mathematics},
	pages = {21--38},
	publisher = {Cambridge University Press},
	title = {A census of planar triangulations},
	volume = {14},
	year = {1962}}

@article{Tut1963,
	author = {Tutte, William Thomas},
	doi = {https://doi.org/10.4153/CJM-1963-029-x},
	journal = {Canadian Journal of Mathematics},
	pages = {249--271},
	publisher = {Cambridge University Press},
	title = {A census of planar maps},
	volume = {15},
	year = {1963}}

\end{document}